\documentclass[12pt,reqno]{amsart}
\usepackage[utf8]{inputenc}
\usepackage[T1]{fontenc}
\usepackage{lmodern}
\usepackage{amsmath,amssymb,amsthm,mathtools}
\usepackage{xcolor,hyperref}
\usepackage[margin=2.7cm]{geometry}
\usepackage{tikz}
\usepackage{pgfplots}

\hypersetup{colorlinks=false,pdfborder={0 0 0}}

\newcommand{\V}{\mathcal V}
\newcommand{\Emax}{E_{\max}}
\newcommand{\RR}{\mathbb R}

\theoremstyle{plain}
\newtheorem{theorem}{Theorem}[section]
\newtheorem{proposition}[theorem]{Proposition}
\newtheorem{lemma}[theorem]{Lemma}
\newtheorem{corollary}[theorem]{Corollary}
\theoremstyle{definition}
\newtheorem{remark}[theorem]{Remark}

\makeatletter
\renewenvironment{proof}[1][\proofname]{\par
  \pushQED{\qed}%
  \normalfont \topsep6\p@\@plus6\p@\relax
  \trivlist
  \item[\hskip\labelsep\bfseries #1\@addpunct{.}]\ignorespaces
}{%
  \popQED\endtrivlist\@endpefalse
}
\makeatother
\begin{document}

\title[The period function of $p$-Laplacian oscillators]
{The Period Function of $p$-Laplacian Oscillators:  Monotonicity and a Unique Minimum}
\thanks{This research was supported by ANID, 
	FONDECYT grant 1250522 for Marta Garc\'ia-Huidobro,  
	by ANID, FONDECYT grant 1250522 and Centro de
	Modelamiento Matem\'atico (CMM) BASAL fund FB210005 for centers of
	excellence from ANID-Chile for J. Novoa,
 by Centro de Modelamiento Matem\'atico (CMM) BASAL fund FB210005 for centers of
	excellence from ANID-Chile for R.~Man\'asevich }
\author{Marta Garc\'ia-Huidobro}
\address{Departamento de Matem\'atica, Pontificia Universidad\newline
Cat\'olica de Chile, Santiago, Chile}

\author{Ra\'ul Man\'asevich}
\address{Departamento de Ingenier\'ia Matem\'atica and Centro de\newline
Modelamiento Matem\'atico (CMM), Universidad de Chile,\newline Santiago, Chile}

\author{Jorge Novoa}
\address{Departamento de Ingenier\'ia Matem\'atica, Universidad de Chile,
Santiago, Chile}

\date{November 2026}

\begin{abstract}
	For the one-dimensional $p$-Laplacian oscillator
	$(\varphi_p(w'))'+\V'(w)=0$, $p>1$, we give two criteria on the potential
	well under which the minimal period $T(E)$, as a function of the
	energy, has a transition at $p=2$: it is strictly increasing when
	$p\geq2$, and it has exactly one critical energy, a global minimum,
	when $1<p<2$.  The first criterion is that the derivative of
	$\V/(\V')^2$ be strictly increasing (which is the well-known Chicone
	condition for $p=2$); for $1<p<2$ the minimum is then
	nondegenerate.  The second criterion involves the well only through its width
	$D(h)$: if $hD''(h)/D'(h)$ is strictly increasing, then so is
	$ET'(E)/T(E)$.  When $1<p<2$ both require that the period diverge at
	the top of the well.  We also prove a new power inversion, which
	transforms an oscillator into another one of the same type.

	We apply these results to three problems.  For the competing-power
	potential $\V_{p,q}(w)=w^q/q-w^p/p+1/p-1/q$, $1<p<q$, the period has
	the transition.  For $p\geq2$ this was known (Benguria, Depassier and
	Loss for $p=2$; Dolbeault, Garc\'ia-Huidobro and Man\'asevich for
	$p>2$), and we give a simple proof; the case $1<p<2$ was open.  For
	every $p>1$ and $p<q<2p$, the power inversion reduces the problem to
	the exponent $\widehat q=pq/(q-p)>2p$.  This problem motivated our first
	result.
	For the $p$-Laplacian pendulum the period also has the transition, and
	for $p>2$ it remains bounded up to the separatrix; as a consequence, an
	associated Dirichlet problem has solutions with flat cores.  Finally,
	we give a well to which the second criterion applies while no potential
	with the same width satisfies the first criterion.
\end{abstract}

\maketitle

\section{Introduction}

Let
$(a,b)$ be an interval, $-\infty\leq a<b\leq\infty$, let $\V:(a,b)\to\RR$, and
consider the equation
\begin{equation}\label{eq:oscillator}
 (\varphi_p(w'))'+\V'(w)=0,
 \qquad p>1,
\end{equation}
where $\varphi_p(s)=|s|^{p-2}s$.  A solution of~\eqref{eq:oscillator}
is a function $w\in C^1(\RR)$ with values in $(a,b)$ and
$\varphi_p(w')\in C^1(\RR)$, satisfying the equation pointwise.  It  is periodic if there is $\tau>0$ such  that $w(t+\tau)=w(t)$ for all $t\in\RR$; the least such $\tau$ is its
minimal period, which we call the period of the solution. Here we will derive several properties of the period of a solution as a function of its energy $E$.

We shall use the following conditions on $\V$:
\begin{enumerate}
\item[(W1)] $\V\in C^1((a,b))$, and there exist $A\in(a,b)$ and
      $\delta>0$ such that $\V\in C^3((A-\delta,A+\delta))$;
\item[(W2)] $\V(A)=\V'(A)=0$ and $\V''(A)>0$;
\item[(W3)] $(w-A)\V'(w)>0$ for $w\in(a,b)\setminus\{A\}$;
\item[(W4)] $\Emax:=\min\{\V(a^+),\V(b^-)\}$, where $\V(a^+)$ and
      $\V(b^-)$ denote the limits of $\V$ as $w\to a^+$ and as $w\to b^-$.
\end{enumerate}
Clearly $\Emax\in(0,\infty]$.  Along a solution of~\eqref{eq:oscillator} the energy
\begin{equation}\label{eq:energy-def}
 E=\frac{|w'|^p}{p'}+\V(w),
 \qquad p'=\frac p{p-1},
\end{equation}
is constant.  Under \textup{(W1)--(W4)}, every solution with energy
$E\in(0,\Emax)$ is periodic (Lemma~\ref{lem:orbits}), and we denote by
$T(E)$ its period.  Our results give conditions on the
well under which the period has the following property.

\medskip
\noindent\textbf{Transition property.} We say that $T$ has the transition
property if
\begin{enumerate}
\item[(i)] for $p\geq2$, $T$ is strictly increasing on $(0,\Emax)$;
\item[(ii)] for $1<p<2$, there is a unique $E_c\in(0,\Emax)$ with
      $T'(E_c)=0$; moreover $T'<0$ on $(0,E_c)$, $T'>0$ on
      $(E_c,\Emax)$, and $T(E_c)$ is the strict global minimum of the
      period.
\end{enumerate}

Changes of monotonicity type driven by a parameter also occur in the
semilinear case.  In~\cite{HZZ}, He, Zhang and Zheng showed that, for a
family of cubic systems containing an isochronous center, the period is
strictly decreasing, constant or strictly increasing according to the
value of the cubic coefficient.  In the present work the transition is
driven instead by the exponent $p$ of the operator and holds for whole
classes of wells.

Let $w_1(h)<A<w_2(h)$ be the inverse branches
of $\V$ at level $h$, and let $D(h)=w_2(h)-w_1(h)$ be the width of the
well.  For our first result we also need
\begin{enumerate}
\item[(W5)] $\V\in C^3((a,b))$.
\end{enumerate}
Under \textup{(W3)} and \textup{(W5), for $w\neq A$ we set}
\begin{equation}\label{eq:Xi-C}
 \mathcal{C}(w)=\frac1{\V'(w)}-\frac{2\V(w)\V''(w)}{\V'(w)^3},
\end{equation}
the derivative of $\V/(\V')^2$, which is continuous on
$(a,b)\setminus\{A\}$.  In Section~\ref{sec:rate} we show that, under
\textup{(W1)--(W2)}, $\mathcal{C}(w)$ has a finite limit as $w\to A$; we extend $\mathcal{C}(w)$ to $w=A$ by this limit, so that
$\mathcal{C}(w)$ is continuous on $(a,b)$.

\begin{theorem}\label{thm:chicone-p}
Assume \textup{(W1)--(W5)}, let $T(E)$ be the period of the
solution of~\eqref{eq:oscillator} with energy $E\in(0,\Emax)$. If
$\mathcal{C}(w)$ is strictly increasing on $(a,b)$ and, when $1<p<2$,
$T(E)\to+\infty$ as $E\uparrow\Emax$, then $T$ has the transition property.
Moreover, when $1<p<2$, $T''(E_c)>0$.
\end{theorem}

For $p=2$ the monotonicity of $\mathcal{C}(w)$, that is, the convexity of
$\V/(\V')^2$, is Chicone's condition~\cite{Chicone}, and for $p>2$ it is
the condition of~\cite[Theorem~1.2]{DGM}.  For $p>2$,
the proof of Theorem~\ref{thm:chicone-p} shows that it suffices that
$\mathcal{C}(w)$ be nondecreasing, so that Theorem~\ref{thm:chicone-p} contains~\cite[Theorem~1.2]{DGM}, and together
with the power inversion it gives~\cite[Theorem~1.3]{DGM}; only the
Chow--Wang type result~\cite[Theorem~1.1]{DGM} (see~\cite{ChowWang}) is not covered.  For
$1<p<2$ the same condition gives a unique nondegenerate minimum, provided
the period diverges at the top of the well.  The
proof uses the representation of $T$ through the derivative of the width
$D$ (Proposition~\ref{prop:width}), used for $p=2$ in~\cite{Rothe} and,
for the Hamiltonian $F(x)+|y|^n/n$, in~\cite[(4.2)]{BBLT}.

Our second result is the following.

\begin{theorem}\label{thm:logconvexity}
Let $\V$ satisfy \textup{(W1)--(W4)} and $\V\in C^2((a,b))$, and let
$T(E)$ be the period of the solution of~\eqref{eq:oscillator} with
energy $E$.  If
\begin{equation}\label{eq:width-quotient}
 h\longmapsto\frac{hD''(h)}{D'(h)}
 \quad\text{is strictly increasing on }(0,\Emax),
\end{equation}
then, for every $p>1$, $T$ is finite and belongs to $C^1(0,\Emax)$, and
\begin{equation}\label{eq:period-quotient}
 E\longmapsto\frac{ET'(E)}{T(E)}
 \quad\text{is strictly increasing on }(0,\Emax).
\end{equation}
\end{theorem}

For $p=2$, Theorem~\ref{thm:logconvexity} is contained in the proof
of~\cite[Theorem~3]{Rothe}; our proof, based on the representation of
the period through the derivative of the width, applies to every $p>1$, while the coordinates used in~\cite{Rothe}
require a nondegenerate kinetic term.  For $p=2$ the hypotheses of~\cite[Theorem~3]{Rothe}
also give $T'>0$, so the monotonicity of $ET'/T$ is an additional property
of an increasing period; as observed in~\cite[Remark~4.3]{VZ}, it is not a
criterion for the uniqueness of a critical energy of a non monotone period.
For $1<p<2$, Theorem~\ref{thm:logconvexity} is such a criterion: since
$ET'(E)/T(E)\to1/2-1/p<0$ as $E\downarrow0$
(Proposition~\ref{prop:endpoints}), $T$ has at most one critical energy,
and it is a strict global minimum.
Criteria for at most one critical period of separable Hamiltonians are
given in~\cite[Theorem~4.1]{VZ}, \cite[Theorem~1]{Sabatini}
and~\cite{Sabatini2012}.  For the $p$-Laplacian, the last two require the
kinetic term $|y|^{p'}/p'$ to be of class $C^3$, resp.\ $C^\infty$, that
is,$1<p<3/2$ or $p=2$, resp.\ $p'$ an even integer; all three are pointwise
conditions on the potential, while~\eqref{eq:width-quotient} involves only
the width.

Since $T$ depends on the well only through
$D$, Theorem~\ref{thm:logconvexity} gives the transition property
for every well whose
width satisfies~\eqref{eq:width-quotient} and whose period diverges at
the top of the well when $1<p<2$, see Proposition~\ref{prop:endpoints}.
Theorem~\ref{thm:logconvexity} applies to wells not covered by
Theorem~\ref{thm:chicone-p}: in Section~\ref{sec:width-example} we give
a width that satisfies~\eqref{eq:width-quotient} while no potential with
that width has $\mathcal{C}(w)$ increasing.

We end Section~\ref{sec:rate} with a new power inversion,
Proposition~\ref{prop:general-duality}.  It changes an
autonomous $p$-Laplacian oscillator with a positive trajectory into
another oscillator of the same type, whose potential depends on the
original potential and on the energy, and it multiplies the
period by a constant factor.  In particular, for the competing-power potential, it
transforms the problem with exponents $1<p<q<2p$ into the one with
exponents $p$ and $\widehat q=pq/(q-p)>2p$, to which
Theorem~\ref{thm:chicone-p} applies.  This competing-power problem was the
motivation for Theorem~\ref{thm:chicone-p}.

\medskip

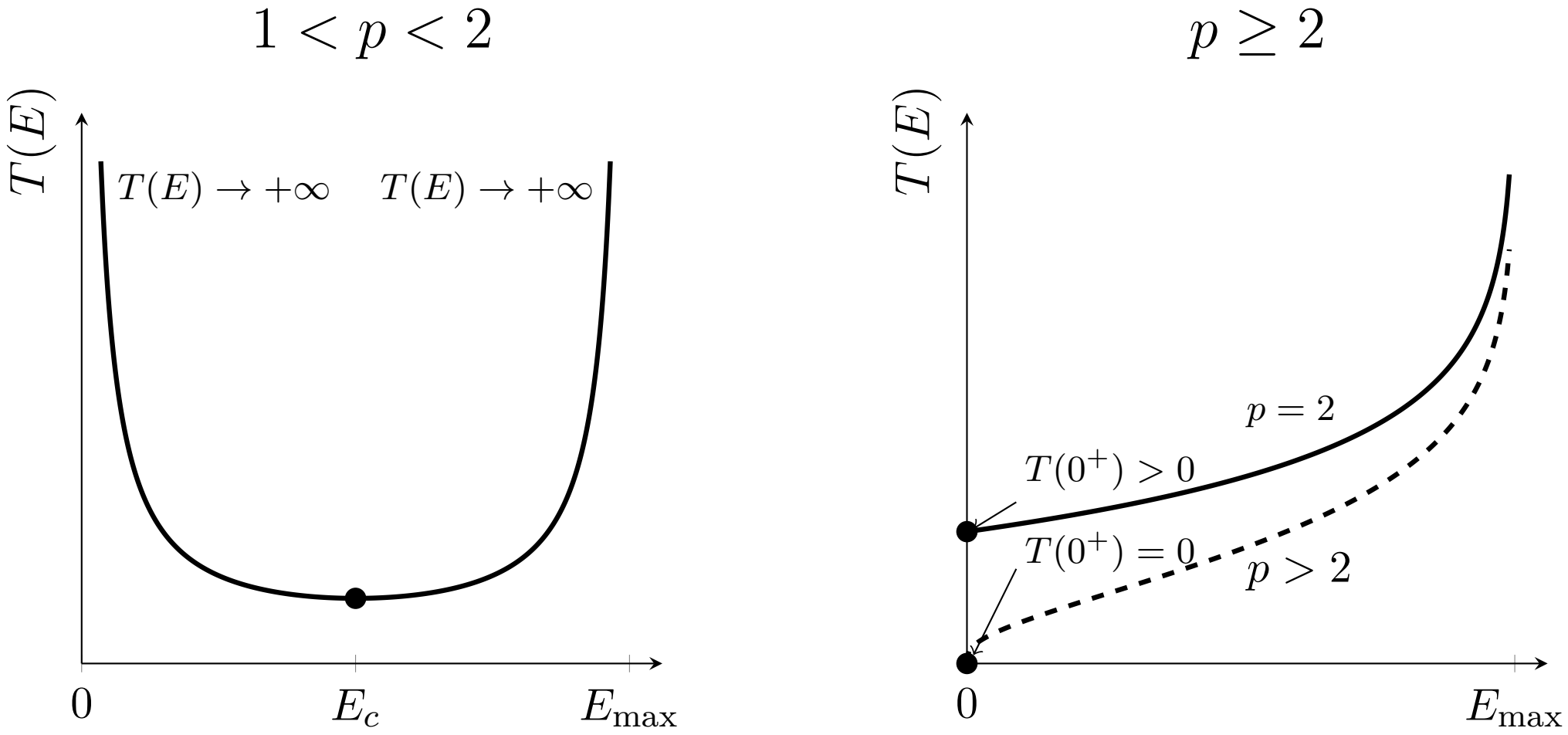
\begin{figure}[htbp]
\centering

\begin{minipage}[t]{0.45\textwidth}
\centering
\begin{tikzpicture}
\begin{axis}[
    width=0.90\linewidth,
    height=6.3cm,
    xmin=0, xmax=1.06,
    ymin=0, ymax=3.55,
    axis lines=left,
    xtick={0,0.5,1},
    xticklabels={$0$,$E_c$,$E_{\max}$},
    xticklabel style={font=\small},
    ytick=\empty,
    xlabel style={yshift=2pt},
    ylabel style={
        at={(axis description cs:-0.00,0.98)},
        anchor=south
    },
    title={$1<p<2$},
    title style={font=\large,yshift=3pt},
    clip=false
]

\addplot[
    very thick,
    black,
    smooth,
    domain=0.035:0.965,
    samples=300
]
{0.11/x + 0.11/(1-x) - 0.02};

\addplot[
    only marks,
    mark=*,
    mark size=2.4pt,
    black
]
coordinates {(0.5,0.42)};

\node[
    font=\scriptsize,
    anchor=west
] at (axis cs:0.035,3.05)
{$T(E)\to+\infty$};

\node[
    font=\scriptsize,
    anchor=east
] at (axis cs:0.966,3.05)
{$T(E)\to+\infty$};
\node[rotate=90, anchor=south, font=\normalsize]
at (axis description cs:-0.015,0.95)
{$T(E)$};
\end{axis}
\end{tikzpicture}
\end{minipage}
\hspace{0.01\textwidth}%
\begin{minipage}[t]{0.45\textwidth}
\centering
\begin{tikzpicture}
\begin{axis}[
    width=0.90\linewidth,
    height=6.3cm,
    xmin=0, xmax=1.06,
    ymin=0, ymax=3.55,
    axis lines=left,
    xtick={0,1},
    xticklabels={$0$,$E_{\max}$},
    xticklabel style={font=\small},
    ytick=\empty,
    xlabel style={yshift=2pt},
    ylabel style={
        at={(axis description cs:-0.00,0.98)},
        anchor=south
    },
    title={$p\ge2$},
    title style={font=\large,yshift=3pt},
    clip=false
]

\addplot[
    very thick,
    black,
    smooth,
    domain=0:0.990,
    samples=300
]
{0.85 - 0.50*ln(1-x)};

\addplot[
    very thick,
    black,
    dashed,
    smooth,
    domain=0:0.990, 
    samples=300
]
{0.20*x + 0.40*x^0.3 - 0.45*ln(1-x)};

\addplot[
    only marks,
    mark=*,
    mark size=2.4pt,
    black
]
coordinates {(0,0.85)};

\addplot[
    only marks,
    mark=*,
    mark size=2.4pt,
    black
]
coordinates {(0,0)};

\node[
    font=\scriptsize,
    anchor=west
] at (axis cs:0.48,1.62)
{$p=2$};

\node[
    font=\small,
    anchor=west
] at (axis cs:0.48,0.59)
{$p>2$};

\node[
    font=\scriptsize,
    anchor=west
] at (axis cs:0.075,1.25)
{$T(0^+)>0$};

\draw[->,thin]
(axis cs:0.09,1.04)
--
(axis cs:0.012,0.87);

\node[
    font=\scriptsize,
    anchor=west
] at (axis cs:0.075,0.72)
{$T(0^+)=0$};

\draw[->,thin]
(axis cs:0.09,0.61)
--
(axis cs:0.012,0.055);
\node[rotate=90, anchor=south, font=\normalsize]
at (axis description cs:-0.015,0.95)
{$T(E)$};
\end{axis}
\end{tikzpicture}
\end{minipage}

\caption{Schematic behavior of the period function for the
	competing-power $p$-Laplacian oscillator. For $1<p<2$, the period
	diverges at both endpoints and has a unique interior minimum.
	For $p=2$, it is strictly increasing and has a finite positive limit
	as $E\downarrow0$. For $p>2$, it is strictly increasing and tends
	to zero as $E\downarrow0$. In all three cases,
	$T(E)\to+\infty$ as $E\uparrow E_{\max}$.}
\label{fig:period-shape}
\end{figure}

In Section~\ref{sec:applications} we apply these results to three
problems.  The first is~\eqref{eq:oscillator} with the competing-power
potential
\begin{equation}\label{eq:pq}
 \V_{p,q}(w)=\frac{w^q}{q}-\frac{w^p}{p}+\frac1p-\frac1q,
 \qquad w>0,\qquad 1<p<q.
\end{equation}
The potential $\V_{p,q}$ has a unique minimum at $w=1$, where it
vanishes, and $\V_{p,q}''(1)=q-p>0$.  Positive periodic orbits surround
$w=1$ and correspond to $0<E<\Emax$, where
$\Emax=\V_{p,q}(0)=1/p-1/q$.
We prove that its period has the transition property for every
$1<p<q$ (Theorem~\ref{thm:intro}).  The monotonicity for $p=2$ and for
$p>2$ was proved in~\cite{BDL} and~\cite{DGM}, respectively; the case
$1<p<2$, in which the period diverges at both ends of the energy
interval, was left open in~\cite{DGM}.  This potential arises in the
sharp interpolation inequality on the circle studied
in~\cite{DGM-interpolation}.  For $q\geq2p$ the function $\mathcal{C}(w)$ is
increasing and Theorem~\ref{thm:chicone-p} applies.  This answers, for
$q\geq2p$, the question left open in~\cite[Appendix~B]{DGM}.  For $p<q<2p$
the function $\mathcal{C}(w)$ need not be increasing: for $p=5/4$ and
$q=3/2$ it is strictly decreasing near the bottom of the well
(Remark~\ref{rem:C-not-increasing}).  In this range we use the power
inversion instead.
Figure~\ref{fig:period-shape} shows the three behaviors.

The second application is the $p$-Laplacian pendulum
$(\varphi_p(w'))'+\sin w=0$, for which $\mathcal{C}(w)$ is increasing.  For $p>2$ its
period stays bounded up to the separatrix, and as a consequence an associated Dirichlet
problem has solutions with flat cores.  The third  application, in
Section \ref{sec:width-example}, is an explicit symmetric well, defined through its width, to which Theorem~\ref{thm:logconvexity} applies while
no potential with the same width has $\mathcal{C}(w)$ increasing; its period nevertheless has the
transition property.

Section~\ref{sec:width} contains preliminaries on the width
representation, Section~\ref{sec:rate} the proofs of
Theorems~\ref{thm:chicone-p} and~\ref{thm:logconvexity} and of
Proposition~\ref{prop:general-duality}, and Section~\ref{sec:applications}
the applications. In the Appendix we justify the differentiations
under the integral sign used in the proofs.

\section{Preliminaries}\label{sec:width}

We state the following standard facts without proof.

\begin{lemma}\label{lem:orbits}
Assume \textup{(W1)--(W4)} and let $0<E<\Emax$.
\begin{enumerate}
\item The equation $\V(w)=E$ has exactly two solutions
      $w_1(E)<A<w_2(E)$ in $(a,b)$, and $\V(w)<E$ exactly for
      $w\in(w_1(E),w_2(E))$.
\item There is a solution of~\eqref{eq:oscillator} with energy $E$, and
      every solution with energy $E$ is periodic, oscillates between
      $w_1(E)$ and $w_2(E)$, and has period
      \begin{equation}\label{eq:period-original}
       T(E)=\frac2{(p')^{1/p}}
       \int_{w_1(E)}^{w_2(E)}(E-\V(w))^{-1/p}\,dw,
      \end{equation}
      where the integral is finite.
\end{enumerate}
\end{lemma}

Recall that $w_1(h)<A<w_2(h)$, $0<h<\Emax$, are the inverse branches of
$\V$ and $D(h)=w_2(h)-w_1(h)$.  Differentiating $\V(w_i(h))=h$ gives
$w_i'(h)=1/\V'(w_i(h))$, hence
\begin{equation}\label{eq:D}
 D'(h)=\frac1{\V'(w_2(h))}-\frac1{\V'(w_1(h))}>0.
\end{equation}
Under \textup{(W1)--(W5)}, $D\in C^3((0,\Emax))$, and we set
\begin{equation}\label{eq:S}
 S(h):=\frac{p-1}{p}D'(h)+hD''(h).
\end{equation}

\begin{proposition}\label{prop:width}
Assume that \textup{(W1)--(W4)} are satisfied.  Then for every $E\in(0,\Emax)$ it holds that
\begin{equation}\label{eq:period-width}
 T(E)=\frac2{(p')^{1/p}}
      \int_0^E D'(h)(E-h)^{-1/p}\,dh.
\end{equation}
If, in addition, \textup{(W5)} holds, then
\begin{equation}\label{eq:period-derivative}
 ET'(E)=\frac2{(p')^{1/p}}
        \int_0^E S(h)(E-h)^{-1/p}\,dh.
\end{equation}
\end{proposition}

Formula~\eqref{eq:period-width} is~\cite[(4.2)]{BBLT}, written for the
Hamiltonian $F(x)+|y|^n/n$, with $n=p'$.  We include its proof, with
additional details, for completeness and for the continuity of our
arguments.

\begin{proof}
Split~\eqref{eq:period-original} at $A$.  On the left branch
$h=\V(w)$ decreases
from $E$ to $0$, whereas on the right branch it increases from $0$ to
$E$.  The inverse branches are continuous on $[0,E]$ and $C^1$ on
$(0,E]$, with $w_i'(h)=1/\V'(w_i(h))$.  For $0<\varepsilon<E$, the
substitution $w=w_1(h)$ on $[w_1(E),w_1(\varepsilon)]$ gives
\[
 \int_{w_1(E)}^{w_1(\varepsilon)}(E-\V(w))^{-1/p}\,dw
 =-\int_\varepsilon^E w_1'(h)(E-h)^{-1/p}\,dh;
\]
both sides are improper only at the turning point, where they
converge.  Letting $\varepsilon\downarrow0$, the left side tends to
$\int_{w_1(E)}^{A}(E-\V(w))^{-1/p}\,dw$, which is finite by
Lemma~\ref{lem:orbits}.  Since the integrand on the right is
nonnegative, the Monotone Convergence Theorem shows that the right side
tends to $\int_0^E(-w_1'(h))(E-h)^{-1/p}\,dh$; hence this integral is
finite and the two limits coincide.  The same argument applies to
$w_2$.  Therefore
\begin{align*}
 \int_{w_1(E)}^A(E-\V(w))^{-1/p}\,dw
 &=-\int_0^Ew_1'(h)(E-h)^{-1/p}\,dh,\\
 \int_A^{w_2(E)}(E-\V(w))^{-1/p}\,dw
 &=\int_0^Ew_2'(h)(E-h)^{-1/p}\,dh.
\end{align*}
Their sum contains $w_2'-w_1'=D'$, proving
\eqref{eq:period-width}.

Assume now \textup{(W5)}.  Substituting $h=Et$ in
\eqref{eq:period-width} gives
\[
 T(E)=\frac2{(p')^{1/p}}\int_0^1F(E,t)\,dt,
 \qquad
 F(E,t)=E^{1/p'}D'(Et)(1-t)^{-1/p}.
\]
By \textup{(W5)}, $D'\in C^1((0,\Emax))$, so for every $t\in(0,1)$ the
function $E\mapsto F(E,t)$ is differentiable on $(0,\Emax)$, and
\begin{align*}
 \frac{\partial F}{\partial E}(E,t)
 &=E^{-1/p}\left(\frac1{p'}D'(Et)+EtD''(Et)\right)(1-t)^{-1/p}\\
 &=E^{-1/p}S(Et)(1-t)^{-1/p}.
\end{align*}
If differentiation under the integral sign is allowed, then
\[
 ET'(E)=\frac2{(p')^{1/p}}E^{1/p'}
 \int_0^1S(Et)\,(1-t)^{-1/p}\,dt,
\]
and changing variables back to $h=Et$ gives~\eqref{eq:period-derivative}.

That differentiation under the integral sign is allowed is shown in
Lemma~\ref{lem:app-width} in Appendix~\ref{app:diff}.
\end{proof}

The next lemma gives the behavior of $T$ at the bottom of the well.
The exponent $1/2-1/p$ in~\eqref{eq:T-bottom} changes sign at $p=2$.  In
the proofs of Theorems~\ref{thm:chicone-p} and~\ref{thm:logconvexity} it
gives the origin of the transition at $p=2$.

\begin{lemma}[Behavior near $E=0$]\label{lem:bottom}
Assume that \textup{(W1)--(W4)} are satisfied.  Then, setting $a_0=\V''(A)>0$,
\begin{equation}\label{eq:D-asymptotic}
 D'(h)\sim\sqrt{\frac2{a_0}}\,h^{-1/2}
 \qquad(h\downarrow0),
\end{equation}
and
\begin{equation}\label{eq:T-bottom}
 T(E)\sim\frac4{(p')^{1/p}\sqrt{2a_0}}
 \mathrm B\left(\frac12,\frac1{p'}\right)E^{1/2-1/p}
 \qquad(\text{as }E\downarrow0),
\end{equation}
where $\mathrm B(x,y)=\int_0^1t^{x-1}(1-t)^{y-1}\,dt$ is the Euler
beta function, for $x,y>0$.  Here $f(h)\sim g(h)$ as $h\downarrow0$ means
that $f(h)/g(h)\to1$ as $h\downarrow0$. We denote by $K_0>0$ the
constant in~\eqref{eq:T-bottom}, so that $E^{1/p-1/2}T(E)\to K_0$ as
$E\downarrow0$.
\end{lemma}

\begin{proof}
Since $\V(A)=\V'(A)=0$ and $\V''(A)=a_0$ by \textup{(W2)}, Taylor's
formula at $A$ gives
\[
 \lim_{w\to A}\frac{\V(w)}{(w-A)^2}=\frac{a_0}2,
 \qquad
 \lim_{w\to A}\frac{\V'(w)}{w-A}=a_0.
\]
Since $w_i(h)\to A$ as $h\downarrow0$ and $\V(w_i(h))=h$, the first
relation gives $(w_i(h)-A)^2\sim2h/a_0$, that is,
$w_2(h)-A\sim\sqrt{2h/a_0}$ and $w_1(h)-A\sim-\sqrt{2h/a_0}$.  The
second relation then gives
\[
 \frac1{\V'(w_2(h))}\sim\frac1{\sqrt{2a_0h}},
 \qquad
 -\frac1{\V'(w_1(h))}\sim\frac1{\sqrt{2a_0h}},
\]
and~\eqref{eq:D} gives~\eqref{eq:D-asymptotic}.  In particular, for
every $E_1<\Emax$, the function $\sqrt h\,D'(h)$ is bounded on
$(0,E_1]$: it has a limit at $0$ and is continuous on $[\delta,E_1]$
for every $\delta>0$.  Formula~\eqref{eq:period-width} gives
\[
 T(E)=\frac2{(p')^{1/p}}E^{1/2-1/p}
 \int_0^1\bigl[\sqrt{Et}\,D'(Et)\bigr]
 t^{-1/2}(1-t)^{-1/p}\,dt.
\]
Since $0<Et\leq E$, we have
\[
 \sup_{0<t<1}\Bigl|\sqrt{Et}\,D'(Et)-\sqrt{2/a_0}\Bigr|
 \leq\sup_{0<h\leq E}\Bigl|\sqrt h\,D'(h)-\sqrt{2/a_0}\Bigr|
 \longrightarrow0\qquad(E\downarrow0),
\]
so the expression in square brackets tends uniformly to $\sqrt{2/a_0}$;
it is also bounded for $E\leq E_1$.  The remaining factor
$t^{-1/2}(1-t)^{-1/p}$ is integrable, with integral
$\mathrm B(1/2,1-1/p)=\mathrm B(1/2,1/p')$.  The Dominated Convergence
Theorem yields
\[
 T(E)\sim\frac2{(p')^{1/p}}\sqrt{\frac2{a_0}}\,
 \mathrm B\Bigl(\frac12,\frac1{p'}\Bigr)E^{1/2-1/p},
\]
which is~\eqref{eq:T-bottom} because $2\sqrt{2/a_0}=4/\sqrt{2a_0}$.
\end{proof}

\section{Proofs of main results}\label{sec:rate}

In this section we prove our main results, Theorems~\ref{thm:chicone-p} and~\ref{thm:logconvexity}.
We also prove Proposition~\ref{prop:general-duality}, which plays a key role in the applications.

In the proof of Theorem~\ref{thm:chicone-p} we use the function
\begin{equation}\label{eq:G-def}
 G(E)=E^{1/2+1/p}\,T'(E),\qquad 0<E<\Emax.
\end{equation}
With $\mathcal{C}(w)$ as in~\eqref{eq:Xi-C}, set
\[
 \Delta(h)=\mathcal{C}(w_2(h))-\mathcal{C}(w_1(h)),\qquad 0<h<\Emax.
\]
\begin{lemma}\label{lem:weighted}
Assume that \textup{(W1)--(W5)} are satisfied.  Then
$T\in C^2(0,\Emax)$ and
\begin{equation}\label{eq:Gprime}
 G'(E)=\frac1{(p')^{1/p}\sqrt E}\int_0^1
 \Bigl[\frac{p-1}{p}\,\Delta(Et)+Et\,\Delta'(Et)\Bigr](1-t)^{-1/p}\,dt.
\end{equation}
Thus $G'>0$ whenever $\Delta>0$ and $\Delta'\geq0$.  Moreover, with
$K_0$ as in Lemma~\ref{lem:bottom},
\begin{equation}\label{eq:Glimit}
 \lim_{E\downarrow0}G(E)=\Bigl(\frac12-\frac1p\Bigr)K_0.
\end{equation}
\end{lemma}

To prove Lemma~\ref{lem:weighted} we need some preparatory facts.
We first study $\mathcal{C}(w)$ for $w$ near $A$.
Set $x=w-A$, $a_0=\V''(A)>0$, and $b_0=\V^{(3)}(A)$. Since $\V\in C^3$ near $A$ by \textup{(W1)}, the
Taylor expansion for $\V$ gives
\begin{align*}
 \V(A+x)&=\frac{a_0}2x^2+\frac{b_0}6x^3+o(x^3),\\
 \V'(A+x)&=a_0x+\frac{b_0}2x^2+o(x^2),
 \qquad \V''(A+x)=a_0+b_0x+o(x).
\end{align*}
Here $o(x^k)$ denotes a function $q(x)$ such that $q(x)/x^k\to0$ as $x\to0$.
Using $(1+u)^{-1}=1-u+o(u)$ as $u\to0$, we obtain
\[
 \frac1{\V'(A+x)}=\frac1{a_0x}\Bigl(1-\frac{b_0}{2a_0}x+o(x)\Bigr).
\]
Moreover,
\[
 2\V(A+x)\V''(A+x)=a_0^2x^2\Bigl(1+\frac{4b_0}{3a_0}x+o(x)\Bigr),
 \qquad
 \V'(A+x)^3=a_0^3x^3\Bigl(1+\frac{3b_0}{2a_0}x+o(x)\Bigr),
\]
so that
\[
 \frac{2\V(A+x)\V''(A+x)}{\V'(A+x)^3}
 =\frac1{a_0x}\Bigl(1-\frac{b_0}{6a_0}x+o(x)\Bigr).
\]
Subtracting these two expansions,
\[
 \mathcal{C}(A+x)=\frac1{a_0x}\Bigl(-\frac{b_0}{3a_0}x+o(x)\Bigr)
 =-\frac{b_0}{3a_0^2}+\frac{o(x)}{a_0x},
\]
and $o(x)/(a_0x)\to0$ as $x\to0$.
Therefore
\begin{equation}\label{eq:C-centre-limit}
 \mathcal{C}(w)\longrightarrow-\frac{b_0}{3a_0^2}
 \qquad(\text{as }w\to A).
\end{equation}
This is the limit used in the Introduction to extend $\mathcal{C}(w)$ to $w=A$.

Next, since $\V(w_1(h))=\V(w_2(h))=h$, differentiating~\eqref{eq:D} gives
\begin{equation}\label{eq:Delta-width}
 \begin{aligned}
 \Delta(h)
 &=\frac1{\V'(w_2)}-\frac1{\V'(w_1)}
   -2h\left(\frac{\V''(w_2)}{\V'(w_2)^3}
            -\frac{\V''(w_1)}{\V'(w_1)^3}\right)\\
 &=D'(h)+2hD''(h),
 \end{aligned}
\end{equation}
where $w_i=w_i(h)$.
From~\eqref{eq:Delta-width} we have $hD''(h)=\bigl(\Delta(h)-D'(h)\bigr)/2$.
Substituting this in the definition~\eqref{eq:S} of $S$, we obtain
\[
 S(h)=\frac{p-1}{p}D'(h)+\frac{\Delta(h)-D'(h)}2
 =\frac{\Delta(h)}2+\Bigl(\frac{p-1}{p}-\frac12\Bigr)D'(h),
\]
hence
\begin{equation}\label{eq:S-Delta}
 S(h)=\frac{\Delta(h)}2+\Bigl(\frac12-\frac1p\Bigr)D'(h).
\end{equation}

\begin{proof}[Proof of Lemma~\ref{lem:weighted}]
Substituting $h=Et$ in~\eqref{eq:period-derivative} gives
\[
 ET'(E)=\frac{2}{(p')^{1/p}}E^{1/p'}\int_0^1S(Et)(1-t)^{-1/p}\,dt,
\]
that implies
\begin{equation}\label{eq:G-S}
 G(E)=\frac{2}{(p')^{1/p}}\int_0^1F(E,t)\,dt,
 \qquad F(E,t)=\sqrt E\,S(Et)(1-t)^{-1/p}.
\end{equation}
We have
\[
 \frac{\partial F}{\partial E}(E,t)
 =\Bigl(\frac{S(Et)}{2\sqrt E}+\sqrt E\,t\,S'(Et)\Bigr)(1-t)^{-1/p}
 =\frac1{2\sqrt E}\bigl(S+2hS'\bigr)\big|_{h=Et}(1-t)^{-1/p}.
\]
If differentiation under the integral sign is allowed, then
\begin{equation}\label{eq:Gprime-S}
 G'(E)=\frac{1}{(p')^{1/p}\sqrt E}\int_0^1\bigl(S+2hS'\bigr)\big|_{h=Et}
 (1-t)^{-1/p}\,dt.
\end{equation}
From~\eqref{eq:S}, $S=(1-1/p)D'+hD''$ gives $S'=(2-1/p)D''+hD'''$, so
\[
 S+2hS'=\Bigl(1-\frac1p\Bigr)D'+\Bigl(5-\frac2p\Bigr)hD''+2h^2D''',
\]
while $\Delta=D'+2hD''$ and $\Delta'=3D''+2hD'''$ give
\[
 \Bigl(1-\frac1p\Bigr)\Delta+h\Delta'
 =\Bigl(1-\frac1p\Bigr)D'+\Bigl(5-\frac2p\Bigr)hD''+2h^2D''' .
\]
Hence $S+2hS'=(1-1/p)\Delta+h\Delta'$, and~\eqref{eq:Gprime-S}
becomes~\eqref{eq:Gprime}.

That differentiation under the integral sign is allowed, so that
$G\in C^1(0,\Emax)$ and~\eqref{eq:Gprime} holds, is shown in
Lemma~\ref{lem:app-G} in Appendix~\ref{app:diff}.  As $T'=E^{-1/2-1/p}G$, also $T\in C^2(0,\Emax)$.

Finally, from~\eqref{eq:G-S} and~\eqref{eq:S-Delta} we obtain
\[
 G(E)=\frac{\sqrt E}{(p')^{1/p}}\int_0^1\Delta(Et)(1-t)^{-1/p}\,dt
 +\Bigl(\frac12-\frac1p\Bigr)\frac{2\sqrt E}{(p')^{1/p}}\int_0^1D'(Et)(1-t)^{-1/p}\,dt,
\]
and, by~\eqref{eq:period-width} with $h=Et$, the last term equals
$(1/2-1/p)E^{1/p-1/2}T(E)$.  By~\eqref{eq:C-centre-limit}, $\Delta(h)\to
\mathcal{C}(A)-\mathcal{C}(A)=0$ as $h\downarrow0$, and $\Delta$ is bounded on $(0,E_1]$ for
every $E_1<\Emax$; the first term therefore vanishes as $E\downarrow0$,
while Lemma~\ref{lem:bottom} gives $E^{1/p-1/2}T(E)\to K_0>0$.  This
proves~\eqref{eq:Glimit}.
\end{proof}

\begin{proof}[Proof of Theorem~\ref{thm:chicone-p}]
Since by hypothesis $\mathcal{C}(w)$ is strictly increasing on $(a,b)$ and of class $C^1$ for $w\neq A$,
we have $\mathcal{C}'(w)\geq0$ for $w\in(a,b)\setminus\{A\}$.  Since
$w_1(h)<w_2(h)$ and $w_i'(h)=1/\V'(w_i(h))$, $i=1,2$, we obtain
\begin{equation}\label{eq:Delta-positive-derivative}
 \Delta(h)=\mathcal{C}(w_2(h))-\mathcal{C}(w_1(h))>0
 \quad\text{and}\quad
 \Delta'(h)
 =\frac{\mathcal{C}'(w_2(h))}{\V'(w_2(h))}
 -\frac{\mathcal{C}'(w_1(h))}{\V'(w_1(h))}\geq0,
\end{equation}
because $\V'(w_2)>0>\V'(w_1)$.  By Lemma~\ref{lem:weighted}, $G'>0$, so
$G$ is strictly increasing, and $G(0^+)=(1/2-1/p)K_0$.

We first prove~\textup{(i)} of the transition property.  If $p\geq2$, then $G(0^+)\geq0$, so $G>0$ on
$(0,\Emax)$ and $T'=E^{-1/2-1/p}G>0$.  Thus $T$ is strictly increasing on
$(0,\Emax)$.
If $p>2$, the same conclusion holds when $\mathcal{C}(w)$ is only
nondecreasing on $(a,b)$.  Indeed, then
$\Delta(h)=\mathcal{C}(w_2(h))-\mathcal{C}(w_1(h))\geq0$, because
$w_1(h)<w_2(h)$, and the identity for $G(E)$ obtained at the end of the
proof of Lemma~\ref{lem:weighted} gives
\[
 G(E)\geq\Bigl(\frac12-\frac1p\Bigr)E^{1/p-1/2}T(E)>0,
 \qquad 0<E<\Emax,
\]
so again $T'=E^{-1/2-1/p}G>0$.

We now prove~\textup{(ii)} of the transition property.  Let $1<p<2$.  Then $G(0^+)<0$.  We claim that $G$ vanishes somewhere
in $(0,\Emax)$.  Indeed, if not, then, since $G$ is continuous and
$G(0^+)<0$, we would have $G(E)<0$ for all $E\in(0,\Emax)$, so that $T$
would be strictly decreasing on $(0,\Emax)$, contradicting the assumption
$T(E)\to+\infty$ as $E\uparrow\Emax$.  Thus $G$ takes both signs;
being continuous and strictly increasing, it has exactly one zero $E_c$,
with $G<0$ on $(0,E_c)$ and $G>0$ on $(E_c,\Emax)$, and $T'$ has the
same signs.  Hence $T(E_c)$ is the strict global minimum of $T$, and $T$
has the transition property.  Finally,
$G'=(1/2+1/p)E^{-1/2+1/p}T'+E^{1/2+1/p}T''$ and $T'(E_c)=0$ give
\[
 T''(E_c)=E_c^{-1/2-1/p}G'(E_c)>0.\qedhere
\]
\end{proof}

\medskip
\label{sec:criterion}
For the proof of Theorem~\ref{thm:logconvexity} we define the functions
$g,\Phi\colon(-\infty,\log\Emax)\to\mathbb R$, where $\log\Emax=+\infty$ if
$\Emax=\infty$, by
\[
 g(v)=\log D'(e^v),
 \qquad
 \Phi(s)=\log T(e^s).
\]
They are well defined because $D'>0$ on $(0,\Emax)$ by~\eqref{eq:D}, and
$0<T<\infty$ on $(0,\Emax)$ by Lemma~\ref{lem:orbits}.  Moreover,
$g'(v)=hD''(h)/D'(h)$ with $h=e^v$, and, at every point where $T$ is
differentiable, $\Phi'(s)=ET'(E)/T(E)$ with $E=e^s$.

\begin{proof}[Proof of Theorem~\ref{thm:logconvexity}]
Since by hypothesis $\V\in C^2((a,b))$ and, by \textup{(W3)},
$\V'(w)\neq0$ for $w\neq A$, the inverse function theorem applied to
$\V(w_i(h))=h$ gives $w_1,w_2\in C^2((0,\Emax))$.  Hence
$D'=w_2'-w_1'\in C^1((0,\Emax))$, and $g\in C^1$.  By
\eqref{eq:width-quotient}, $g'$ is strictly increasing, so $g$ is
strictly convex.  This is the key property used below.

Fix $E\in(0,\Emax)$.  By Lemma~\ref{lem:bottom}, there are
$\delta\in(0,E/2)$ and $M>0$ such that
\[
 0<D'(h)\leq Mh^{-1/2}\qquad(0<h<\delta).
\]
Since $D'\in C^1((0,\Emax))$, $D'$ is continuous on $[\delta,E]$; write
$M_E=\max_{h\in[\delta,E]}D'(h)$.  Then
\begin{align*}
 \int_0^\delta D'(h)(E-h)^{-1/p}\,dh
 &\leq M(E-\delta)^{-1/p}\int_0^\delta h^{-1/2}\,dh
 =2M\sqrt\delta\,(E-\delta)^{-1/p},\\
 \int_\delta^E D'(h)(E-h)^{-1/p}\,dh
 &\leq M_E\int_\delta^E(E-h)^{-1/p}\,dh
 =p'M_E(E-\delta)^{1/p'}.
\end{align*}
Both bounds are finite because $p>1$. Formula~\eqref{eq:period-width}
therefore gives $0<T(E)<\infty$.

Substituting $h=Et$ in~\eqref{eq:period-width} gives
\[
 T(E)=\frac2{(p')^{1/p}}E^{1/p'}
       \int_0^1 D'(Et)(1-t)^{-1/p}\,dt.
\]
With $E=e^s$, this becomes
\begin{equation}\label{eq:fixed-interval-general}
 T(e^s)=\frac2{(p')^{1/p}}
      \int_0^1 e^{s/p'}D'(e^st)(1-t)^{-1/p}\,dt.
\end{equation}

On the other hand, in Lemma~\ref{lem:app-T-C1} in Appendix~\ref{app:diff} it is shown that
\[
 \frac{d}{ds}T(e^s)=\frac2{(p')^{1/p}}e^{s/p'}
 \int_0^1\Bigl(\frac1{p'}+g'(s+\log t)\Bigr)
 D'(e^st)(1-t)^{-1/p}\,dt,
\]
and that this derivative is continuous in $s$; therefore
$T\in C^1(0,\Emax)$.

Let $s_0\ne s_1$ belong to $(-\infty,\log\Emax)$, let
$\theta\in(0,1)$, and put $s_\theta=\theta s_0+(1-\theta)s_1$.
For $0<t<1$, the arguments $s_0+\log t$, $s_1+\log t$, and
$s_\theta+\log t$ belong to the domain of $g$, and
$s_\theta+\log t=\theta(s_0+\log t)+(1-\theta)(s_1+\log t)$.  Since
$s_0+\log t\neq s_1+\log t$, the strict convexity of $g$ gives
\begin{equation}\label{eq:g-strict-convex}
 g(s_\theta+\log t)
 <\theta g(s_0+\log t)+(1-\theta)g(s_1+\log t).
\end{equation}
For the integrand in~\eqref{eq:fixed-interval-general},
\[
 f_s(t)=e^{s/p'}D'(e^st)(1-t)^{-1/p},
 \qquad 0<t<1,
\]
we have $f_s(t)>0$, since $D'>0$, and
\[
 \log f_s(t)=\frac{s}{p'}
             +g(s+\log t)-\frac1p\log(1-t).
\]
We evaluate this identity at $s=s_\theta$ and compare its three terms with
the corresponding terms at $s_0$ and $s_1$.  The first term is affine in
$s$, so
\[
 \frac{s_\theta}{p'}=\theta\frac{s_0}{p'}+(1-\theta)\frac{s_1}{p'}.
\]
The last term does not depend on $s$, so
\[
 -\frac1p\log(1-t)=\theta\Bigl(-\frac1p\log(1-t)\Bigr)
 +(1-\theta)\Bigl(-\frac1p\log(1-t)\Bigr).
\]
Adding these two identities and~\eqref{eq:g-strict-convex}, we obtain
\[
 \log f_{s_\theta}(t)<\theta\log f_{s_0}(t)+(1-\theta)\log f_{s_1}(t)
 =\log\bigl(f_{s_0}(t)^\theta f_{s_1}(t)^{1-\theta}\bigr).
\]
Since the exponential function is strictly increasing, it follows that
\[
 0<f_{s_\theta}(t)<f_{s_0}(t)^\theta f_{s_1}(t)^{1-\theta}
 \qquad(0<t<1).
\]
H\"older's inequality with conjugate exponents $1/\theta$ and
$1/(1-\theta)$ gives
\begin{align*}
 \frac{(p')^{1/p}}2 T(e^{s_\theta}) =\int_0^1 f_{s_\theta}(t)\,dt&<\int_0^1 f_{s_0}(t)^\theta f_{s_1}(t)^{1-\theta}\,dt\\
 &\leq\left(\int_0^1 f_{s_0}(t)\,dt\right)^\theta
       \left(\int_0^1 f_{s_1}(t)\,dt\right)^{1-\theta}\\
 &=\frac{(p')^{1/p}}2
       T(e^{s_0})^\theta T(e^{s_1})^{1-\theta}.
\end{align*}
The last expression is finite by the first part of the proof.
The first inequality is strict because its integrands have a continuous,
strictly positive difference on $(0,1)$; its integral is therefore
strictly positive.  Taking logarithms gives the strict convexity inequality
\[
 \Phi(s_\theta)<\theta\Phi(s_0)+(1-\theta)\Phi(s_1).
\]
Since $\Phi$ is differentiable and strictly convex, $\Phi'$ is strictly
increasing.  Finally, $\Phi'(s)=e^sT'(e^s)/T(e^s)$.  Taking $E=e^s$, which is a strictly
increasing bijection of $(-\infty,\log\Emax)$ onto $(0,\Emax)$, we obtain
that $E\mapsto ET'(E)/T(E)$ is strictly increasing on $(0,\Emax)$, which
is~\eqref{eq:period-quotient}.
\end{proof}

\begin{corollary}\label{cor:logslope}
Under the assumptions of Theorem~\ref{thm:logconvexity}, and without
assuming that $T(E)\to+\infty$ as $E\uparrow\Emax$, the period has at most
one critical energy, and any such energy is a strict global minimum.
\end{corollary}

\begin{proof}
The sign of $T'$ is the sign of $ET'/T$, which is strictly increasing
by~\eqref{eq:period-quotient}.  It can therefore change at most once,
and only from negative to positive.
\end{proof}

\begin{proposition}\label{prop:endpoints}
Assume the hypotheses of Theorem~\ref{thm:logconvexity}.  Then
\begin{equation}\label{eq:logslope-bottom}
 \lim_{E\downarrow0}\frac{ET'(E)}{T(E)}=\frac12-\frac1p.
\end{equation}
Consequently:
\begin{enumerate}
\item[(i)] if $p\geq2$, $T$ is strictly increasing on $(0,\Emax)$;
\item[(ii)] if $1<p<2$ and $T(E)\to+\infty$ as $E\uparrow\Emax$, there is a
      unique $E_c\in(0,\Emax)$ with $T'(E_c)=0$; moreover $T'<0$ on
      $(0,E_c)$ and $T'>0$ on $(E_c,\Emax)$, so that $T(E_c)$ is the
      strict global minimum of the period.
\end{enumerate}
Thus $T$ has the transition property.
\end{proposition}

\begin{proof}
By Lemma~\ref{lem:bottom}, $T(E)\sim K_0E^{1/2-1/p}$ as $E\downarrow0$, with $K_0$ as in
Lemma~\ref{lem:bottom}.  Taking logarithms in
$T(e^s)/\bigl(K_0e^{(1/2-1/p)s}\bigr)\to1$ gives
\[
 \Phi(s)-\Bigl(\frac12-\frac1p\Bigr)s\longrightarrow\log K_0
 \qquad(s\to-\infty).
\]
Writing
\[
 \Phi(s)-\Phi(s-1)
 =\Bigl[\Phi(s)-\Bigl(\frac12-\frac1p\Bigr)s\Bigr]
 -\Bigl[\Phi(s-1)-\Bigl(\frac12-\frac1p\Bigr)(s-1)\Bigr]
 +\frac12-\frac1p,
\]
we obtain $\Phi(s)-\Phi(s-1)\to1/2-1/p$ as $s\to-\infty$.

Since $\Phi$ is differentiable and convex, $\Phi'$ is nondecreasing.  By
the mean value theorem, $\Phi(s)-\Phi(s-1)=\Phi'(\xi)$ for some
$\xi\in(s-1,s)$, and therefore
\[
 \Phi'(s-1)\leq\Phi(s)-\Phi(s-1)\leq\Phi'(s).
\]
Since $\Phi'$ is nondecreasing, it has a limit
$\ell=\inf\Phi'\in[-\infty,\infty)$ as $s\to-\infty$.  Letting
$s\to-\infty$ in the right inequality gives $1/2-1/p\leq\ell$; in
particular $\ell$ is finite.  Letting $s\to-\infty$ in the left inequality,
and using $\Phi'(s-1)\to\ell$, gives $\ell\leq1/2-1/p$.  Hence
$\ell=1/2-1/p$.  Since $\Phi'(s)=ET'(E)/T(E)$ with $E=e^s$, and
$s\to-\infty$ if and only if $E\downarrow0$, this
is~\eqref{eq:logslope-bottom}.
\medskip

By Theorem~\ref{thm:logconvexity}, the function
$E\mapsto ET'(E)/T(E)$ is strictly increasing and has limit
$1/2-1/p$ at zero.  If $p\geq2$, then $1/2-1/p\geq0$, so $ET'(E)/T(E)>0$
and hence $T'(E)>0$ for every $E\in(0,\Emax)$.  This proves~\textup{(i)}.
\medskip

Let $1<p<2$.  Then $1/2-1/p<0$, so $ET'(E)/T(E)$ is negative near
zero.  If $s_*=\log\Emax$, the function $\Phi(s)=\log T(e^s)$ tends to
$+\infty$ as $s\uparrow s_*$.  If $\Phi'\leq0$ on $(-\infty,s_*)$, then
$\Phi$ would be nonincreasing and hence bounded above near $s_*$, a
contradiction.  Thus $\Phi'$ takes both signs; being strictly
increasing and continuous, it has exactly one zero $s_c$, with $\Phi'<0$
on $(-\infty,s_c)$ and $\Phi'>0$ on $(s_c,s_*)$.  Since
$\Phi'(s)=e^sT'(e^s)/T(e^s)$, the energy $E_c=e^{s_c}$ satisfies
$T'(E_c)=0$, $T'<0$ on $(0,E_c)$ and $T'>0$ on $(E_c,\Emax)$.  This
proves~\textup{(ii)}.
\end{proof}

\medskip
\label{sec:inversion}
We now prove the power inversion.  Let $p>1$, $m>1$ and $m'=m/(m-1)$,
let $I\subset(0,\infty)$ be an open interval and $U\in C^1(I)$, and
consider
\begin{equation}\label{eq:general-inversion-equation}
	(\varphi_p(w'))'+U'(w)=0.
\end{equation}
As for~\eqref{eq:oscillator}, a solution of~\eqref{eq:general-inversion-equation}
is a function $w\in C^1(\RR)$ with values in $I$ and
$\varphi_p(w')\in C^1(\RR)$, satisfying the equation pointwise.

\begin{proposition}\label{prop:general-duality}
	Let $w$ be a solution of~\eqref{eq:general-inversion-equation} with
	energy $e$, that is, $|w'|^p/p'+U(w)=e$.  Since $I\subset(0,\infty)$, the set
	$J=\{y^{1-m}:y\in I\}$ is an open subinterval of $(0,\infty)$.  Define
	\begin{equation}\label{eq:general-dual-potential}
		\widetilde U_{e,m}(v)
		=v^{pm'}\bigl[U(v^{1-m'})-e\bigr],\qquad v\in J.
	\end{equation}
	Then
	\begin{equation}\label{eq:general-inversion-orbit}
		v(\tau)=\Bigl[w\!\left(\frac{\tau}{m-1}\right)\Bigr]^{1-m},
		\qquad \tau\in\RR,
	\end{equation}
	is a solution of
	\begin{equation}\label{eq:general-dual-equation}
		(\varphi_p(v_\tau))_\tau+\widetilde U_{e,m}'(v)=0
	\end{equation}
	with energy $0$, that is, $|v_\tau|^p/p'+\widetilde U_{e,m}(v)=0$.
	Moreover:
	\begin{enumerate}
	\item[(i)] $w$ is periodic with period $T$ if and only if $v$ is
	      periodic with period $(m-1)T$;
	\item[(ii)] applying the same transformation to $v$, with $m'$ in place
	      of $m$, with $\widetilde U_{e,m}$ in place of $U$ and with energy
	      $0$ in place of $e$, gives back $w$ and $U-e$:
	      \[
	       \Bigl[v\!\left(\frac{t}{m'-1}\right)\Bigr]^{1-m'}=w(t)
	       \quad(t\in\RR),
	       \qquad
	       y^{pm}\,\widetilde U_{e,m}(y^{1-m})=U(y)-e
	       \quad(y\in I).
	      \]
	\end{enumerate}
\end{proposition}

\begin{proof}[Proof of Proposition~\ref{prop:general-duality}]
	In what follows, $w$ is evaluated at $t=\tau/(m-1)$. We have
	\[
	v_\tau=-w^{-m}w',\qquad v^{pm'}=w^{-pm},
	\]
	and therefore
	\[
	\frac{|v_\tau|^p}{p'}
	=v^{pm'}\frac{|w'|^p}{p'}=v^{pm'}(e-U(w)).
	\]
	Set $\ell=m(p-1)$. Since
	\[
	\varphi_p(v_\tau)=-w^{-\ell}\varphi_p(w'),
	\]
	differentiating the flux gives
	\begin{equation}\label{eq:general-dual-flux}
		(\varphi_p(v_\tau))_\tau
		=\frac{\ell}{m-1}w^{-\ell-1}|w'|^p
		+\frac1{m-1}w^{-\ell}U'(w).
	\end{equation}
	On the other hand,
	\begin{align*}
		\widetilde U_{e,m}'(v)
		&=pm'v^{pm'-1}(U(w)-e)
		+(1-m')v^{pm'-m'}U'(w)\\
		&=-\frac{\ell}{m-1}w^{-\ell-1}|w'|^p
		-\frac1{m-1}w^{-\ell}U'(w),
	\end{align*}
	where $U(w)-e=-|w'|^p/p'$,
	$pm'/p'=\ell/(m-1)$, and $1-m'=-1/(m-1)$.
	Together with~\eqref{eq:general-dual-flux}, this proves the equation.
	The computation uses $w\in C^1$ and $\varphi_p(w')\in C^1$, so it
	also holds at extrema of the orbit.
	
	The map $y\mapsto y^{1-m}$ is injective on $(0,\infty)$.  Hence, for
	$P>0$, $v(\tau+P)=v(\tau)$ for all $\tau\in\RR$ if and only if
	$w(t+P/(m-1))=w(t)$ for all $t\in\RR$.  Thus $P$ is a period of $v$ if
	and only if $P/(m-1)$ is a period of $w$, which gives~(i).

	For~(ii), we use $m'-1=1/(m-1)$ and $(1-m)(1-m')=1$.  For $t\in\RR$,
	\[
	\Bigl[v\!\left(\frac{t}{m'-1}\right)\Bigr]^{1-m'}
	=\bigl[v((m-1)t)\bigr]^{1-m'}
	=\bigl[w(t)^{1-m}\bigr]^{1-m'}=w(t).
	\]
	For $y\in I$ we have $y^{1-m}\in J$ and $(y^{1-m})^{1-m'}=y$, so,
	by~\eqref{eq:general-dual-potential} and $(1-m)m'=-m$,
	\[
	\widetilde U_{e,m}(y^{1-m})=y^{(1-m)pm'}\bigl[U(y)-e\bigr]
	=y^{-pm}\bigl[U(y)-e\bigr].
	\]
	Multiplying by $y^{pm}$ gives the second identity in~(ii).
\end{proof}

For $p=2$, Proposition~\ref{prop:general-duality} relates the
competing-power potentials with exponents $q$ and $\widehat q=2q/(q-2)$
(see Section~\ref{sec:pq}), and these satisfy $(q-2)(\widehat q-2)=4$.
This is the relation between exponents in the duality of Li and
Dai~\cite{LiDai} and of Gu et al.~\cite{Gu}.

\section{Applications}\label{sec:applications}

\subsection{Competing powers}\label{sec:pq}

\begin{theorem}\label{thm:intro}
Let $1<p<q$.  The period $T(E)$ of~\eqref{eq:oscillator},
with potential~\eqref{eq:pq}, has the transition property.  Moreover,
when $1<p<2$, $T''(E_c)>0$.
\end{theorem}

Let $\V=\V_{p,q}$ be given by~\eqref{eq:pq}, and let
$\Emax=\Emax(p,q)$.  Put
\[
 b:=\left(\frac qp\right)^{1/(q-p)}.
\]
Then the positive well is $(0,b)$ and
\begin{equation}\label{eq:Vprime}
 \V'(w)=w^{p-1}(w^{q-p}-1),
 \qquad
 \V''(1)=q-p>0.
\end{equation}
Moreover, $\V(0^+)=\V(b)=\Emax$.  Since $\V\in C^\infty((0,\infty))$,
conditions \textup{(W1)--(W5)} hold on $(0,b)$, that is, with $a=0$, and $A=1$.  At the left endpoint,
\begin{equation}\label{eq:homoclinic-asymptotic}
 \Emax-\V(w)
 =\frac{w^p}{p}\left(1-\frac pqw^{q-p}\right)
 \sim\frac{w^p}{p}
 \qquad(\text{as }w\downarrow0).
\end{equation}
We use~\eqref{eq:homoclinic-asymptotic} to show that
\begin{equation}\label{eq:T-top}
 T(E)\longrightarrow+\infty
 \qquad(\text{as }E\uparrow\Emax).
\end{equation}
Since $\V$ is strictly decreasing on $(0,1)$ with $\V(0^+)=\Emax$, the
left turning point $w_1(E)\in(0,1)$ satisfies $w_1(E)\to0$ as
$E\uparrow\Emax$.  Fix $\varepsilon\in(0,1)$.  For $E\in(0,\Emax)$ with
$w_1(E)<\varepsilon$, the integrand in~\eqref{eq:period-original} is
positive, and $E-\V(w)<\Emax-\V(w)$ for $w\in[\varepsilon,1]$; hence
\[
 T(E)\geq\frac2{(p')^{1/p}}\int_\varepsilon^1(E-\V(w))^{-1/p}\,dw
 \geq\frac2{(p')^{1/p}}\int_\varepsilon^1(\Emax-\V(w))^{-1/p}\,dw.
\]
The right side does not depend on $E$, so
\[
 \liminf_{E\uparrow\Emax}T(E)\geq\frac2{(p')^{1/p}}
 \int_\varepsilon^1(\Emax-\V(w))^{-1/p}\,dw
 \qquad\text{for every }\varepsilon\in(0,1).
\]
By~\eqref{eq:homoclinic-asymptotic},
$(\Emax-\V(w))^{-1/p}\sim p^{1/p}w^{-1}$ as $w\downarrow0$, which is not
integrable at $0$.  Hence the right side tends to $+\infty$ as
$\varepsilon\downarrow0$, and~\eqref{eq:T-top} follows.

In order to prove Theorem~\ref{thm:intro} for $q\geq2p$ we need the following lemma.

\begin{lemma}\label{lem:Cpositive}
		Let $p>1$ and $q\geq2p$.  For the competing-power potential, $\mathcal{C}(w)$
		extends smoothly across $w=1$, and
		\begin{equation}\label{eq:Cpositive}
			\mathcal{C}'(w)>0
			\qquad(0<w<b).
		\end{equation}
	\end{lemma}
	
	\begin{proof}
		If $q=2p$, then
		\[
		\V(w)=\frac{(w^p-1)^2}{2p},
		\qquad
		\mathcal{C}(w)=\frac{1-p}{p}w^{1-2p},
		\qquad
		\mathcal{C}'(w)=\frac{(p-1)(2p-1)}p w^{-2p}>0.
		\]
		Suppose $q>2p$, set $y=w^p$, and define
		\[
		\eta(y)=\operatorname{sgn}(y-1)\sqrt{\V(y^{1/p})}.
		\]
		This is the function $h$ of~\cite[(D2)]{DGM}.  Write $m=q/p>2$ and
		$W(y)=y^m-my+m-1$.  Since $\V(y^{1/p})=W(y)/q$,
		\[
		\eta(y)=\frac1{\sqrt q}\operatorname{sgn}(y-1)\sqrt{W(y)}.
		\]
		
		\emph{Analyticity and $\eta'>0$.}  We have $W(1)=W'(1)=0$ and
		$W''(y)=m(m-1)y^{m-2}>0$, so $W$ is strictly convex on $(0,\infty)$ with
		minimum $0$ at $y=1$.  Hence $W(y)=(y-1)^2R(y)$ with $R$ analytic on
		$(0,\infty)$, $R(1)=W''(1)/2>0$, and $R(y)=W(y)/(y-1)^2>0$ for $y\neq1$.
		Thus $\eta(y)=q^{-1/2}(y-1)\sqrt{R(y)}$ is analytic on $(0,\infty)$.
		For $y\neq1$, differentiating $\eta^2=W/q$ gives $2\eta\eta'=W'/q$;
		since $W'(y)=m(y^{m-1}-1)$ has the sign of $y-1$, as $\eta$ does,
		$\eta'>0$.  Moreover $\eta'(1)=\sqrt{R(1)/q}>0$.
		
		\emph{Convexity of $\eta$ and of $(\eta')^{-2}$.}  This is
		\cite[Lemma~4.2]{DGM}; we include a complete proof.  For $y\neq1$,
		$(\sqrt W)''=W''/(2\sqrt W)-(W')^2/(4W^{3/2})$, so
		\[
		4\sqrt q\,W^{3/2}\eta''=\operatorname{sgn}(y-1)P(y),
		\qquad P:=2WW''-(W')^2 .
		\]
		Expanding,
		\[
		P(y)=-m^2+2m(m-1)^2y^{m-2}-2m^2(m-2)y^{m-1}+m(m-2)y^{2m-2},
		\]
		so $P(1)=m\bigl(-m+2(m-1)^2-2m(m-2)+m-2\bigr)=0$ and
		\[
		P'(y)=2m(m-1)(m-2)y^{m-3}\bigl(y^m-my+m-1\bigr)
		=2m(m-1)(m-2)y^{m-3}W(y)\geq0 .
		\]
		Hence $P\leq0$ on $(0,1]$ and $P\geq0$ on $[1,\infty)$, so
		$\eta''\geq0$ for $y\neq1$, and at $y=1$ by continuity.
		
		From $2\eta\eta'=W'/q$ and $\eta^2=W/q$ we get
		$(\eta')^{-2}=4q\,u$ with $u=W/(W')^2$, for $y\neq1$.  Differentiating twice gives
		\[
		u''=\frac{N}{(W')^4},
		\qquad
		N:=6W(W'')^2-3(W')^2W''-2WW'W''' .
		\]
		Substituting $W'=m(y^{m-1}-1)$, $W''=m(m-1)y^{m-2}$ and
		$W'''=m(m-1)(m-2)y^{m-3}$, one finds
		$N=m^2(m-1)y^{m-3}Q(y)$, where 
		$$Q(y)=2(m-1)(m-2)-m(2m-1)y+2(m-1)(2m-1)y^{m-1}$$
		$$      -2(m-2)(2m-1)y^m+(m-2)y^{2m-1}.$$
		Now $Q(1)=Q'(1)=0$ and
		\[
		Q''(y)=2(m-1)(m-2)(2m-1)y^{m-3}W(y)\geq0,
		\]
		so $Q$ is convex with a double zero at $y=1$, and $Q\geq0$.  Therefore
		$((\eta')^{-2})''=4q\,u''\geq0$ for $y\neq1$, and at $y=1$ by
		continuity.  Summarizing,
		\[
		\eta''\geq0,
		\qquad
		\bigl((\eta')^{-2}\bigr)''\geq0
		\qquad\text{on }(0,\infty).
		\]
		Set
		\[
		K(y):=-\frac1{\eta'}\left(\frac{y^{-1/p'}}{\eta'}\right)'
		=y^{-1/p'}\frac{\eta''}{(\eta')^3}
		+\frac1{p'}y^{-1/p'-1}\frac1{(\eta')^2}.
		\]
		For $w\ne1$, differentiation of $\eta^2=\V(w)$ gives
		\[
		\frac{dw}{dy}=\frac1p y^{-1/p'},
		\qquad
		\frac{y^{-1/p'}}{\eta'}=\frac{2p\eta}{\V'(w)}.
		\]
		Hence, with $'$ denoting $d/dy$ and $\V',\V''$ evaluated at $w$,
		\begin{align*}
			K(y)
			&=-\frac{2p}{\eta'}\Bigl(\frac{\eta}{\V'}\Bigr)'
			=-\frac{2p}{\eta'}\left[
			\frac{\eta'}{\V'}-
			\frac{\eta\V''}{(\V')^2}\frac{dw}{dy}\right].
		\end{align*}
		Since $\eta\,\frac{dw}{dy}\big/\eta'=\frac1p y^{-1/p'}\eta/\eta'
		=\frac1p\cdot\frac{2p\eta^2}{\V'}=\frac{2\V}{\V'}$, this is
		\[
		K(y)=-2p\left[\frac1{\V'}-\frac{2\V\V''}{(\V')^3}\right]
		=-2p\mathcal{C}(w),
		\]
		with extension across $w=1$ by analyticity.  To differentiate $K$, we use
			$\bigl((\eta')^{-2}\bigr)'=-2\eta''/(\eta')^3$ and write
			\[
			K=\frac1{p'}y^{-1/p'-1}(\eta')^{-2}-\frac12y^{-1/p'}\bigl((\eta')^{-2}\bigr)'.
			\]
		Direct differentiation yields
		\begin{align*}
			K'(y)
			&=-\frac12 y^{-1/p'}\bigl((\eta')^{-2}\bigr)''
			-\frac3{p'}y^{-1/p'-1}\frac{\eta''}{(\eta')^3}\\
			&\qquad-\frac1{p'}\Bigl(\frac1{p'}+1\Bigr)y^{-1/p'-2}\frac1{(\eta')^2}<0.
		\end{align*}
		The first two terms are $\leq0$ by the convexity of $\eta$ and of
		$(\eta')^{-2}$, and the last term is strictly negative because $1/p'>0$.  Since $K(y)=-2p\mathcal{C}(w)$ with $w=y^{1/p}$,
		\[
		\mathcal{C}'(w)=-\frac1{2p}K'(y)\frac{dy}{dw}>0,
		\]
		including at $w=1$ by the smooth extension.
	\end{proof}
\medskip

\begin{proof}[Proof of Theorem~\ref{thm:intro} for $\mathbf{q\geq2p}$]
It is a consequence of Theorem~\ref{thm:chicone-p} and
Lemma~\ref{lem:Cpositive}.  Indeed,
by Lemma~\ref{lem:Cpositive}, $\mathcal{C}(w)$ is strictly
increasing on $(0,b)$, and $T(E)\to+\infty$ as $E\uparrow\Emax$
by~\eqref{eq:T-top}.  Hence Theorem~\ref{thm:chicone-p} applies and gives
the transition property and, when $1<p<2$, $T''(E_c)>0$.
\end{proof}

\begin{remark}\label{rem:DGM-pq}
For $2<p<q$, the monotonicity of $T$ in Theorem~\ref{thm:intro} was
proved in~\cite[Theorem~1.3]{DGM}.  For $q\geq2p$, the proof given here,
as a consequence of Theorem~\ref{thm:chicone-p}, is shorter.  Moreover,
the argument of this section treats all $p>1$ in a unified way.
\end{remark}

\begin{remark}\label{rem:C-not-increasing}
For $p < q < 2p$ the function $\mathcal C (w)$ need not be increasing, To see this, take $p=5/4$ and $q=3/2$, so $p<q<2p$, and set $\V=\V_{p,q}$ and
$s=w^{1/4}$. For $w\ne1$, factoring the numerator gives
\begin{align*}
 \frac{\V(w)}{(\V'(w))^2}
 &=\frac{2}{15}\frac{5s^6-6s^5+1}{s^2(s-1)^2}\\
 &=\frac{2}{15}\bigl(5w^{1/2}+4w^{1/4}+3+2w^{-1/4}+w^{-1/2}\bigr).
\end{align*}
Since $\mathcal C (w) = \frac{d}{dw} \frac{\V(w)}{(\V'(w))^2}$, we obtain
\[
 \mathcal C'(1)
 =\frac{2}{15}\left(-\frac54-\frac34+\frac58+\frac34\right)
 =-\frac1{12}.
\]
Thus $\mathcal C$ is strictly decreasing near $w=1$, and the monotonicity hypothesis of Theorem \ref{thm:chicone-p} fails for
these exponents.
\end{remark}
\medskip

As Remark~\ref{rem:C-not-increasing} shows, for $p<q<2p$ the function
$\mathcal{C}(w)$ need not be increasing, so
Theorem~\ref{thm:chicone-p} cannot be applied directly in general.  Instead, we use
the power inversion of Proposition~\ref{prop:general-duality} to reduce
this case to the one already proved.  We present here only what is needed for
the proof of Theorem~\ref{thm:intro}.

Let $p<q<2p$, and set
\[
 m=\frac qp\in(1,2),
 \qquad
 \widehat q=pm'=\frac{pq}{q-p}.
\]
Since $q\mapsto pq/(q-p)$ is strictly decreasing on $(p,\infty)$ and takes
the value $2p$ at $q=2p$, we have $\widehat q>2p$.  For $\kappa>p$ we write
$T_{p,\kappa}$ for the period function of~\eqref{eq:oscillator} with
potential $\V_{p,\kappa}$, and $\Emax(p,\kappa)=1/p-1/\kappa$, which is the
value of $\Emax$ for $\V_{p,\kappa}$.  Note that
$\Emax(p,q)=(m-1)/(pm)$ and $\Emax(p,\widehat q)=1/(pm)$.  For
$0<E<\Emax(p,q)$ put
\[
 \rho(E)=1-\frac{E}{\Emax(p,q)}\in(0,1),
 \qquad
 E^*(E)=\frac{1-\rho(E)^{m-1}}{pm}.
\]

\begin{proposition}\label{prop:duality}
Let $p<q<2p$ and $0<E<\Emax(p,q)$.  If $w$ is a solution
of~\eqref{eq:oscillator} with $\V=\V_{p,q}$ and energy $E$, then
\begin{equation}\label{eq:dual-orbit-short}
 v(\tau)=\rho(E)^{(m-1)/p}
 \Bigl[w\!\left(\frac{\tau}{m-1}\right)\Bigr]^{1-m},
 \qquad\tau\in\RR,
\end{equation}
is a solution of~\eqref{eq:oscillator} with $\V=\V_{p,\widehat q}$ and
energy $E^*(E)$.  The map $E\mapsto E^*(E)$ is an increasing bijection of
$(0,\Emax(p,q))$ onto $(0,\Emax(p,\widehat q))$, and for
$0<E<\Emax(p,q)$,
\begin{equation}\label{eq:dual-period-short}
 T_{p,\widehat q}(E^*(E))=(m-1)T_{p,q}(E),
 \qquad
 T_{p,q}'(E)=\frac{\rho(E)^{m-2}}{m-1}\,T_{p,\widehat q}'(E^*(E)).
\end{equation}
If, moreover, $T_{p,q}'(E)=0$, then
\begin{equation}\label{eq:dual-second}
 T_{p,q}''(E)=\frac{\rho(E)^{2m-4}}{m-1}\,T_{p,\widehat q}''(E^*(E)).
\end{equation}
\end{proposition}

\begin{proof}
Write $\rho=\rho(E)$.  The function $w$ takes values in $(0,b)$, where
$b=(q/p)^{1/(q-p)}$, and is a solution of
$(\varphi_p(w'))'+U'(w)=0$ with
\[
 U(w)=\frac{w^{pm}}{pm}-\frac{w^p}{p}=\V_{p,q}(w)-\Emax(p,q),
 \qquad w\in(0,b),
\]
and energy
\[
 e=E-\Emax(p,q)=-\frac{m-1}{pm}\rho=-\frac{\rho}{pm'}.
\]
We apply Proposition~\ref{prop:general-duality} with $I=(0,b)$.  Since
$(1-m')m=-m'$ and $(1-m')p+pm'=p$,
\[
 \widetilde U_{e,m}(u)=u^{pm'}\bigl[U(u^{1-m'})-e\bigr]
 =\frac1{pm}-\frac{u^p}{p}+\frac{\rho}{pm'}u^{pm'},
\]
so $u(\tau)=w(\tau/(m-1))^{1-m}$ is a solution of
\[
 (\varphi_p(u_\tau))_\tau+\rho u^{pm'-1}-u^{p-1}=0,
 \qquad
 \frac{|u_\tau|^p}{p'}+\frac{\rho}{pm'}u^{pm'}-\frac{u^p}{p}+\frac1{pm}=0.
\]
Set $a=\rho^{(m-1)/p}$, so that $v=au$.  Since $pm'-p=p/(m-1)$, we have
$\rho a^{p-pm'}=1$.  Multiplying the equation for $u$ by $a^{p-1}$ and the
energy identity by $a^p$, and using $pm'=\widehat q$, we obtain
\[
 (\varphi_p(v_\tau))_\tau+v^{\widehat q-1}-v^{p-1}=0,
 \qquad
 \frac{|v_\tau|^p}{p'}+\frac{v^{\widehat q}}{\widehat q}-\frac{v^p}{p}
 +\frac{\rho^{m-1}}{pm}=0.
\]
Since $\V_{p,\widehat q}'(v)=v^{\widehat q-1}-v^{p-1}$ and
$\V_{p,\widehat q}(v)=v^{\widehat q}/\widehat q-v^p/p+1/(pm)$, this says
that $v$ is a solution of~\eqref{eq:oscillator} with $\V=\V_{p,\widehat q}$
and energy
\[
 \frac1{pm}-\frac{\rho^{m-1}}{pm}=E^*(E).
\]
Here $v>0$, and $\V_{p,\widehat q}(v)\leq E^*(E)<\Emax(p,\widehat q)$, so
$v$ takes values in the well of $\V_{p,\widehat q}$; the regularity
$v\in C^1(\RR)$, $\varphi_p(v_\tau)\in C^1(\RR)$ follows from that of $u$,
given by Proposition~\ref{prop:general-duality}.

Since $\rho'(E)=-1/\Emax(p,q)=-pm/(m-1)$,
\[
 \frac{dE^*}{dE}=-\frac{(m-1)\rho^{m-2}\rho'(E)}{pm}=\rho^{m-2}>0,
\]
and $E^*(0^+)=0$, $E^*(\Emax(p,q)^-)=1/(pm)=\Emax(p,\widehat q)$.  Hence
$E\mapsto E^*(E)$ is an increasing bijection of $(0,\Emax(p,q))$ onto
$(0,\Emax(p,\widehat q))$.

By Proposition~\ref{prop:general-duality}(i), the period of $u$ is $m-1$
times that of $w$, and the dilation $v=au$ does not change the period.  By
Lemma~\ref{lem:orbits}, all solutions with a given energy have the same
period, so the first identity in~\eqref{eq:dual-period-short} holds.  By
Lemma~\ref{lem:weighted}, applied to $\V_{p,q}$ and to $\V_{p,\widehat q}$,
both period functions are of class $C^2$.  Differentiating
$T_{p,q}(E)=T_{p,\widehat q}(E^*(E))/(m-1)$ once gives the second identity
in~\eqref{eq:dual-period-short}, and differentiating again gives
\[
 T_{p,q}''(E)=\frac1{m-1}\Bigl[\rho^{2m-4}\,T_{p,\widehat q}''(E^*(E))
 +\frac{d^2E^*}{dE^2}\,T_{p,\widehat q}'(E^*(E))\Bigr].
\]
If $T_{p,q}'(E)=0$, then $T_{p,\widehat q}'(E^*(E))=0$ by the second
identity in~\eqref{eq:dual-period-short}, and~\eqref{eq:dual-second}
follows.
\end{proof}

\begin{proof}[Proof of Theorem~\ref{thm:intro} for $\mathbf{p<q<2p}$]
Since $\widehat q>2p$, the case already proved shows that $T_{p,\widehat q}$
has the transition property and, when $1<p<2$, that
$T_{p,\widehat q}''>0$ at its critical energy.  By
Proposition~\ref{prop:duality}, $E\mapsto E^*(E)$ is an increasing
bijection, and by~\eqref{eq:dual-period-short}, $T_{p,q}'(E)$ has the
sign of $T_{p,\widehat q}'(E^*(E))$, because $\rho(E)^{m-2}/(m-1)>0$.

If $p\geq2$, then $T_{p,\widehat q}'>0$, hence $T_{p,q}'>0$ on
$(0,\Emax(p,q))$.

If $1<p<2$, let $\widehat E_c$ be the unique critical energy of
$T_{p,\widehat q}$, and let $E_c$ be such that $E^*(E_c)=\widehat E_c$.
Since $E^*$ is increasing, $T_{p,q}'<0$ on $(0,E_c)$,
$T_{p,q}'(E_c)=0$, and $T_{p,q}'>0$ on $(E_c,\Emax(p,q))$; thus $E_c$ is
the unique critical energy of $T_{p,q}$ and $T_{p,q}(E_c)$ is its strict
global minimum.  Finally, by~\eqref{eq:dual-second},
$T_{p,q}''(E_c)=\rho(E_c)^{2m-4}T_{p,\widehat q}''(\widehat E_c)/(m-1)>0$.
\end{proof}

\subsection{The $p$-Laplacian pendulum}\label{sec:pendulum}

We consider the $p$-Laplacian pendulum
\begin{equation}\label{eq:p-pendulum}
	\bigl(\varphi_p(w')\bigr)'+\sin w=0,
	\qquad p>1,
\end{equation}
with potential
\[
\V(w)=1-\cos w,
\qquad -\pi<w<\pi,
\qquad \Emax=2.
\]
\begin{proposition}[Period of the $p$-Laplacian pendulum]
	\label{prop:p-pendulum}
	Let $T_p(E)$ denote the period of the periodic orbit of
	\eqref{eq:p-pendulum} surrounding $w=0$, with energy $E\in(0,2)$.
	\begin{enumerate}
		\item If $1<p<2$, then $T_p$ has exactly one critical energy $E_c$,
		which is its strict global minimum, and $T_p''(E_c)>0$.
		\item If $p\geq2$, then $T_p$ is strictly increasing on $(0,2)$.
		\item As $E\uparrow2$, $T_p(E)\to+\infty$ if $1<p\leq2$, while
		$T_p(E)$ has a finite limit if $p>2$.
		\item As $E\downarrow0$, $T_p(E)\to+\infty$ if $1<p<2$,
		$T_2(E)\to2\pi$, and $T_p(E)\to0$ if $p>2$.
	\end{enumerate}
\end{proposition}

\begin{proof}
	The inverse branches of $\V$ are
	\[
	w_2(h)=2\arcsin\sqrt{\frac h2},
	\qquad
	w_1(h)=-w_2(h),
	\]
	and therefore
	\[
	D(h)=4\arcsin\sqrt{\frac h2},
	\qquad
	D'(h)=\frac2{\sqrt{h(2-h)}}.
	\]
	The width formula~\eqref{eq:period-width} becomes
	\[
	T_p(E)=\frac4{(p')^{1/p}}
	\int_0^E
	\frac{dh}{\sqrt{h(2-h)}\,(E-h)^{1/p}}.
	\]
	
	Assume that $1<p\leq2$, and let $\delta=2-E$.  For fixed
	$\varepsilon\in(0,1)$ and $E\in(2-\varepsilon,2)$   ,
	the substitution $r=E-h$, together with $h\leq2$ and $2-h=\delta+r$, gives
	\[
	T_p(E)\geq \frac4{(p')^{1/p}\sqrt2}
	\int_0^\varepsilon
	(\delta+r)^{-1/2}r^{-1/p}\,dr
	\geq \frac4{(p')^{1/p}\,2}
	\int_\delta^\varepsilon r^{-1/2-1/p}\,dr,
	\]
	where in the second inequality we used $\delta+r\leq2r$ for $r\geq\delta$.
	Since $1/2+1/p\geq1$, the last integral diverges as $\delta\downarrow0$.
	Thus $T_p(E)\to+\infty$ as $E\uparrow2$, which proves the first part of~(3).
	
	Since $\V\in C^\infty(-\pi,\pi)$, conditions \textup{(W1)--(W5)} hold
	with $A=0$.  Moreover,
	\[
	\mathcal{C}(w)=\frac{\tan(w/2)}{2\cos^2(w/2)},
	\qquad
	\mathcal{C}'(w)=\frac{2-\cos w}{4\cos^4(w/2)}>0,
	\]
	and $\mathcal{C}(0)=0$ agrees with~\eqref{eq:C-centre-limit}, since
	$\V'''(0)=0$.  Hence $\mathcal{C}(w)$ is strictly increasing on $(-\pi,\pi)$, and we can apply Theorem~\ref{thm:chicone-p}, which gives assertions (1) and (2).
	
	If $p>2$, then
	$2-h\geq E-h$ for $0<h<E$, and the width formula gives
	\[
	T_p(E)\leq\frac4{(p')^{1/p}}
	\int_0^E h^{-1/2}(E-h)^{-1/2-1/p}\,dh
	=\frac4{(p')^{1/p}}\,
	\mathrm B\left(\frac12,\frac12-\frac1p\right)E^{-1/p}.
	\]
	The beta function is finite because $1/2-1/p>0$.  Since $T_p$ is
	increasing and bounded near $E=2$, it has a finite limit there.  This
	proves the third assertion.

	For the fourth assertion, $\V''(0)=1$, so Lemma~\ref{lem:bottom} gives
	\[
	T_p(E)\sim\frac{4}{(p')^{1/p}\sqrt2}\,
	\mathrm B\Bigl(\frac12,\frac1{p'}\Bigr)E^{1/2-1/p}
	\qquad(E\downarrow0),
	\]
	that is, with $c_p=4(p')^{-1/p}2^{-1/2}\mathrm B(\frac12,\frac1{p'})>0$,
	\[
	\frac{T_p(E)}{c_pE^{1/2-1/p}}\longrightarrow1
	\qquad(E\downarrow0).
	\]
	If $1<p<2$, then $1/2-1/p<0$, so $E^{1/2-1/p}\to+\infty$ and hence
	$T_p(E)\to+\infty$.  If $p>2$, then $1/2-1/p>0$, so $E^{1/2-1/p}\to0$
	and hence $T_p(E)\to0$.  If $p=2$, then $E^{1/2-1/p}=1$, $p'=2$ and
	$\mathrm B(\frac12,\frac12)=\pi$, so $T_2(E)\to c_2=\frac4{\sqrt2\sqrt2}\,\pi=2\pi$.
	This proves the fourth assertion.
\end{proof}

\begin{remark}[Special-function representation]\label{rem:pendulum-special}
	Substituting $h=Et$ in the width formula gives
	\[
	T_p(E)=\frac{2\sqrt2}{(p')^{1/p}}
	E^{1/2-1/p}\int_0^1
	t^{-1/2}(1-t)^{-1/p}\left(1-\frac E2t\right)^{-1/2}\,dt.
	\]
	Euler's integral representation of the Gauss hypergeometric function
	therefore yields
	\[
	T_p(E)=\frac{2\sqrt2}{(p')^{1/p}}
	\mathrm B\left(\frac12,1-\frac1p\right)E^{1/2-1/p}
	{}_2F_1\left(\frac12,\frac12;\frac32-\frac1p;\frac E2\right).
	\]
	For $p=2$, this reduces to
	\[
	T_2(E)=4\mathrm K\left(\sqrt{E/2}\right),
	\qquad
	\mathrm K(k):=\int_0^{\pi/2}(1-k^2\sin^2\theta)^{-1/2}\,d\theta,
	\]
	where $\mathrm K$ is the complete elliptic integral of the first kind.
\end{remark}

The finiteness of $T_p(2^-)$ for $p>2$ has a direct consequence for
the Dirichlet problem
\begin{equation}\label{eq:pendulum-dirichlet}
	\bigl(\varphi_p(u')\bigr)'+\sin u=0
	\quad\text{in }(0,L),
	\qquad u(0)=u(L)=0.
\end{equation}
A solution is a function $u\in C^1([0,L])$ with
$\varphi_p(u')\in C^1([0,L])$ satisfying~\eqref{eq:pendulum-dirichlet}
pointwise.  Set
\begin{equation}\label{eq:tau0}
	\tau_0=\frac1{(p')^{1/p}}\int_0^\pi\frac{dw}{(1+\cos w)^{1/p}},
\end{equation}
the time needed to travel along the separatrix $E=2$ from $w=0$ to
$w=\pi$.  The integral is finite if and only if $p>2$, since
$1+\cos w\sim(\pi-w)^2/2$ as $w\uparrow\pi$.  For $p>2$,
\[
 \tau_0=(2p')^{-1/p}\,\mathrm B\Bigl(\frac12,\frac12-\frac1p\Bigr),
\]
with $\mathrm B$ the beta function of Lemma~\ref{lem:bottom}.
If $p>2$, then $T_p(2^-)=4\tau_0$.  Indeed, in the representation of
Remark~\ref{rem:pendulum-special} the integrand
$E^{1/2-1/p}t^{-1/2}(1-t)^{-1/p}(1-Et/2)^{-1/2}$ increases with $E$, and
monotone convergence gives
\[
T_p(2^-)=\frac{2\sqrt2}{(p')^{1/p}}\,2^{1/2-1/p}
\int_0^1t^{-1/2}(1-t)^{-1/2-1/p}\,dt
=\frac{4}{(2p')^{1/p}}\mathrm B\Bigl(\frac12,\frac12-\frac1p\Bigr)
=4\tau_0.
\]

\begin{corollary}[Flat cores]\label{cor:dead-core}
	Let $p>2$ and $L>2\tau_0$.  Then~\eqref{eq:pendulum-dirichlet} has a
	positive solution $u$ such that $u\equiv\pi$ on an interval of length
	$L-2\tau_0$, a flat core at the saddle level.  If $1<p\leq2$, no solution of~\eqref{eq:pendulum-dirichlet}
	attains the values $\pm\pi$.
\end{corollary}

\begin{proof}
	Let $p>2$.  For $0\leq\xi\leq\pi$ put
	\[
	x(\xi)=\int_0^\xi\bigl(p'(1+\cos w)\bigr)^{-1/p}\,dw .
	\]
	Since $p>2$, $x(\pi)=\tau_0<\infty$.  The function $x$ is continuous
	and strictly increasing on $[0,\pi]$, and of class $C^1$ on $[0,\pi)$
	with $x'(\xi)=(p'(1+\cos\xi))^{-1/p}>0$.  Let
	$v\colon[0,\tau_0]\to[0,\pi]$ be its inverse.  Then $v(0)=0$,
	$v(\tau_0)=\pi$, and $v\in C^1([0,\tau_0))$ with
	\[
	v'=\bigl(p'(1+\cos v)\bigr)^{1/p},
	\qquad
	\varphi_p(v')=\bigl(p'(1+\cos v)\bigr)^{1/p'} .
	\]
	Differentiating the last identity, for $0\leq x<\tau_0$,
	\[
	\bigl(\varphi_p(v')\bigr)'
	=\frac1{p'}\bigl(p'(1+\cos v)\bigr)^{1/p'-1}\,(-p'\sin v)\,v'
	=-\sin v,
	\]
	since $1/p'-1+1/p=0$.  As $x\uparrow\tau_0$, we have $v'(x)\to0$. By the mean value theorem,
$v'(\tau_0)=0$, so $v\in C^1([0,\tau_0])$. Consequently,
$\varphi_p(v')$ is continuous on $[0,\tau_0]$. Since
$(\varphi_p(v'))'(x)\to-\sin\pi=0$ as $x\uparrow\tau_0$, the same
argument gives $(\varphi_p(v'))'(\tau_0)=0$ and
$\varphi_p(v')\in C^1([0,\tau_0])$. Thus
$(\varphi_p(v'))'+\sin v=0$ on $[0,\tau_0]$.  Define
	\[
	u(x)=
	\begin{cases}
		v(x), & 0\leq x\leq\tau_0,\\
		\pi, & \tau_0\leq x\leq L-\tau_0,\\
		v(L-x), & L-\tau_0\leq x\leq L.
	\end{cases}
	\]
	Each piece solves the equation, since $\sin\pi=0$.  At the junctions,
	$u$ and $u'$ are continuous because $v(\tau_0)=\pi$ and
	$v'(\tau_0)=0$.  Moreover $\varphi_p(u')$ is continuous and its
	derivative equals $-\sin u$ on each piece, which is continuous on
	$[0,L]$.  Hence $\varphi_p(u')\in C^1([0,L])$, and $u$ is a positive
	solution of~\eqref{eq:pendulum-dirichlet} with $u\equiv\pi$ on an
	interval of length $L-2\tau_0$.
	\medskip
    
 Now we prove the second assertion. Let $1<p\leq2$ and suppose that a solution attains $\pm\pi$.  Let
	$x_0$ be the smallest point with $|u(x_0)|=\pi$; replacing $u$ by $-u$
	we may assume $u(x_0)=\pi$.  The energy
	$E=|u'|^p/p'+1-\cos u$ is constant and $E\geq\V(\pi)=2$.  If $E>2$,
	then $u'$ never vanishes, so $u$ is strictly monotone and cannot satisfy
	$u(0)=u(L)=0$.  Hence $E=2$, and $|u'|=(p'(1+\cos u))^{1/p}>0$
	wherever $|u|<\pi$.  Let $x_1\in[0,x_0)$ be the last zero of $u$ before
	$x_0$.  On $(x_1,x_0)$ we have $0<u<\pi$, so $u$ is strictly increasing
	there and
	\[
	x_0-x_1=\frac1{(p')^{1/p}}\int_0^\pi\frac{dw}{(1+\cos w)^{1/p}}
	=+\infty,
	\]
	because $2/p\geq1$.  This contradiction proves the last assertion.
	
\end{proof}

 \subsection{A width beyond Theorem~\ref{thm:chicone-p}}
\label{sec:width-example}
\medskip

The width criterion of Theorem~\ref{thm:logconvexity} applies to a well
for which the monotonicity hypothesis of Theorem~\ref{thm:chicone-p} fails.

\begin{corollary}\label{prop:width-example}
There exists a well $\mathcal V$ satisfying
\textup{(W1)--(W5)} with $\Emax=1$ whose width $D$
satisfies~\eqref{eq:width-quotient}. For every well satisfying
\textup{(W1)--(W5)} with this width, the monotonicity hypothesis of
Theorem~\ref{thm:chicone-p} fails. The period of every well with width
$D$ has the transition property. In particular, for $1<p\leq2$, it also satisfies
$T(E)\to+\infty$ as $E\uparrow1$.
\end{corollary}

\begin{proof}
For $\varepsilon>0$, set
\[
 F(h)=\left(1+\frac{h}{\varepsilon}\right)^{1/4}(1-h)^{-1/2},
 \qquad
 W(r)=\int_0^r F(t^2)\,dt
\]
for $-\varepsilon<h<1$ and $|r|<1$, respectively. Since
$W'(r)=F(r^2)$ is positive, even, real analytic, and
\[
 W'(r)\leq (1+\varepsilon^{-1})^{1/4}(1-r^2)^{-1/2},
\]
we can conclude that $W$ is an odd diffeomorphism onto $(-L,L)$, where
$L=\lim_{r\uparrow1}W(r)<\infty$. 

Set $\V(w):=(W^{-1}(w))^2$.
For $w=W(r)$ we have $\V'(w)=2r/F(r^2)$, so $w\V'(w)>0$ for $w\ne0$.
Also $\V(0)=\V'(0)=0$, $\V''(0)=2$, and $\V(w)\to1$ as $w\to\pm L$.
This gives \textup{(W1)--(W5)} with $A=0$ and $\Emax=1$. The inverse
branches $\pm W(\sqrt h)$ give $D'(h)=F(h)/\sqrt h$.
\medskip

Write
\[
 R(h)=\frac{hF'(h)}{F(h)}
     =\frac{h}{4(h+\varepsilon)}+\frac{h}{2(1-h)}.
\]
Since both terms in $R$ are strictly increasing, so is
$hD''(h)/D'(h)=-1/2+R(h)$ on $(0,1)$. Thus
\eqref{eq:width-quotient} holds, and Theorem~\ref{thm:logconvexity}
applies.

By equation \eqref{eq:Delta-width}, we get
\[
 \Delta=D'+2hD''=2FR/\sqrt h.
\]
Now set $h_\varepsilon=\sqrt{\varepsilon}$.
Since $h_\varepsilon\to0$ and $\varepsilon/h_\varepsilon\to0$, we have
$R(jh_\varepsilon)\to1/4$ for $j=1,2$ and
$F(2h_\varepsilon)/F(h_\varepsilon)\to2^{1/4}$. Hence
\[
 \frac{\Delta(2h_\varepsilon)}{\Delta(h_\varepsilon)}
 =\frac{F(2h_\varepsilon)}{\sqrt2\,F(h_\varepsilon)}
  \frac{R(2h_\varepsilon)}{R(h_\varepsilon)}
 \longrightarrow 2^{-1/4}<1
 \qquad(\varepsilon\downarrow0).
\]
Thus $\Delta(2h_\varepsilon)<\Delta(h_\varepsilon)$ for any sufficiently
small $\varepsilon>0$. Since $\Delta$ depends only on $D$,
\eqref{eq:Delta-positive-derivative} implies that the monotonicity hypothesis
of Theorem \ref{thm:chicone-p} fails for every well with this width.

Finally, $D'(h)\geq(1-h)^{-1/2}$ and $E-h<1-h$ for $0<h<E<1$.
By~\eqref{eq:period-width},
\[
 T(E)\geq\frac{2}{(p')^{1/p}}
 \int_0^E(1-h)^{-1/2-1/p}\,dh,
\]
which diverges as $E\uparrow1$ for $1<p\leq2$. Theorem~\ref{thm:logconvexity}
and Proposition~\ref{prop:endpoints} give the transition property for
every well with this width, since $T$ depends only on $D$.
\end{proof}

\appendix
\section{Differentiation under the integral sign}\label{app:diff}

In this appendix we justify the differentiation under the integral sign
used in the proofs of Proposition~\ref{prop:width},
Lemma~\ref{lem:weighted} and Theorem~\ref{thm:logconvexity}.

\begin{lemma}\label{lem:app-width}
Assume that \textup{(W1)--(W5)} are satisfied, and let
$F(E,t)=E^{1/p'}D'(Et)(1-t)^{-1/p}$ for $E\in(0,\Emax)$ and $t\in(0,1)$.
Then, for every $E\in(0,\Emax)$,
\[
 \frac{d}{dE}\int_0^1F(E,t)\,dt=\int_0^1\frac{\partial F}{\partial E}(E,t)\,dt.
\]
\end{lemma}

\begin{proof}
By the
nondegeneracy of the minimum, there exist $c_1,c_2>0$ such that, for
$w$ sufficiently close to $A$,
\[
 c_1|w-A|^2\leq \V(w)\leq c_2|w-A|^2,
 \qquad
 c_1|w-A|\leq |\V'(w)|\leq c_2|w-A|.
\]
Since $\V(w_i(h))=h$, it follows that
\[
 |w_i(h)-A|\asymp h^{1/2},
 \qquad
 |\V'(w_i(h))|\asymp h^{1/2}
 \qquad(\text{as }h\downarrow0).
\]
Moreover,
\[
 w_i'(h)=\frac1{\V'(w_i(h))},
 \qquad
 w_i''(h)=-\frac{\V''(w_i(h))}{\V'(w_i(h))^3}.
\]
Since $\V''$ is bounded near $A$, these identities give
\[
 D'(h)=O(h^{-1/2}),
 \qquad
 D''(h)=O(h^{-3/2}),
 \qquad
 S(h)=O(h^{-1/2})
 \qquad(\text{as }h\downarrow0).
\]
Fix $E_1\in(0,\Emax)$.  By the last estimate there  exists $h_0\in(0,E_1)$ and $C_0>0$ such that $|S(h)|\leq C_0h^{-1/2}$ for
$0<h\leq h_0$.  By \textup{(W5)}, $S$ is continuous on $(0,\Emax)$, so
$M=\max_{[h_0,E_1]}|S|$ is finite.  For $h_0\leq h\leq E_1$ we have
$h^{1/2}\leq E_1^{1/2}$, hence
\[
 |S(h)|\leq M=Mh^{1/2}h^{-1/2}\leq ME_1^{1/2}h^{-1/2}.
\]
Combining this bound on $[h_0,E_1]$ with the bound
$|S(h)|\leq C_0h^{-1/2}$ on $(0,h_0]$, we obtain
\[
 |S(h)|\leq Ch^{-1/2}\quad(0<h\leq E_1),
 \qquad C=\max\{C_0,ME_1^{1/2}\}.
\]

Let $0<E_0<E_1<\Emax$.  For $E\in[E_0,E_1]$ and $0<t<1$ we
have $0<Et\leq E_1$, so $|S(Et)|\leq C(Et)^{-1/2}$ and
\[
 \left|\frac{\partial F}{\partial E}(E,t)\right|
 \leq g(t):=CE_0^{-1/p-1/2}\,t^{-1/2}(1-t)^{-1/p}.
\]
The function $g$ belongs to $L^1(0,1)$ because $p>1$, and it does not
depend on $E\in[E_0,E_1]$.  Let $E\in(E_0,E_1)$ and let $k\neq0$ be such that
$E+k\in[E_0,E_1]$.  For each $t\in(0,1)$, the mean value theorem gives
$\theta=\theta(t,k)\in(0,1)$ with
\[
 \frac{F(E+k,t)-F(E,t)}{k}=\frac{\partial F}{\partial E}(E+\theta k,t),
\]
so the difference quotients are bounded by $g(t)$, and they converge to
$\partial F/\partial E(E,t)$ as $k\to0$.  By the Dominated Convergence
Theorem,
\[
 \frac1k\left(\int_0^1F(E+k,t)\,dt-\int_0^1F(E,t)\,dt\right)
 \longrightarrow\int_0^1\frac{\partial F}{\partial E}(E,t)\,dt
 \qquad(k\to0).
\]
Since $0<E_0<E_1<\Emax$ are arbitrary, differentiation under the integral
sign is allowed at every $E\in(0,\Emax)$.
\end{proof}

\begin{lemma}\label{lem:app-G}
Assume that \textup{(W1)--(W5)} are satisfied, and let
$F(E,t)=\sqrt E\,S(Et)(1-t)^{-1/p}$ for $E\in(0,\Emax)$ and $t\in(0,1)$.
Then the function $G$ in~\eqref{eq:G-def}  is $C^1$ on
$(0,\Emax)$, and \eqref{eq:Gprime} holds.
\end{lemma}

\begin{proof}
Differentiating $w_i'=1/\V'(w_i)$ twice gives
\[
 w_i''=-\frac{\V''(w_i)}{\V'(w_i)^3},
 \qquad
 w_i'''=-\frac{\V'''(w_i)}{\V'(w_i)^4}+\frac{3\V''(w_i)^2}{\V'(w_i)^5}.
\]
By the expansions of $\V$ and $\V'$ at $A$ obtained in Section~\ref{sec:rate},
$\V'(A+x)^2/\V(A+x)\to2a_0$ as $x\to0$; since $\V(w_i(h))=h$ and
$w_i(h)\to A$ as $h\downarrow0$, this gives $\V'(w_i(h))^2/h\to2a_0$.
Moreover, $\V''$ and $\V'''$ are bounded near $A$ by \textup{(W1)}.
Therefore $h^{1/2}|w_i'(h)|$, $h^{3/2}|w_i''(h)|$ and $h^{5/2}|w_i'''(h)|$
are bounded as $h\downarrow0$, and so is $h^{j-1/2}|D^{(j)}(h)|$ for
$j=1,2,3$.  By \textup{(W5)}, $D^{(j)}$ is continuous on $(0,\Emax)$.
Hence, for $0<E_0<E_1<\Emax$, there is a constant $M$, depending on
$E_1$, such that
\[
 |D^{(j)}(h)|\leq Mh^{1/2-j}\qquad(0<h\leq E_1,\ j=1,2,3),
\]
and therefore, since $1-1/p<1$ and $5-2/p<5$,
\[
 |S(h)+2hS'(h)|\leq 8Mh^{-1/2}\qquad(0<h\leq E_1).
\]
For $E\in[E_0,E_1]$ and $0<t<1$ we have $E_0t\leq Et\leq E_1$, so
\[
 \left|\frac{\partial F}{\partial E}(E,t)\right|
 \leq\frac{8M(E_0t)^{-1/2}}{2\sqrt{E_0}}(1-t)^{-1/p}
 =\frac{4M}{E_0}\,t^{-1/2}(1-t)^{-1/p}.
\]
The right side belongs to $L^1(0,1)$ because $p>1$, and it does not
depend on $E\in[E_0,E_1]$.  As in the proof of
Lemma~\ref{lem:app-width}, the mean value theorem and the Dominated
Convergence Theorem show that differentiation under the integral sign is
allowed at every $E\in(E_0,E_1)$.  Moreover, $\partial F/\partial E$ is
continuous in $E$ for each $t\in(0,1)$, so the Dominated Convergence
Theorem also shows that $G'$ is continuous on $(E_0,E_1)$.  Since
$0<E_0<E_1<\Emax$ are arbitrary, $G\in C^1(0,\Emax)$ and~\eqref{eq:Gprime}
holds.
\end{proof}

\begin{lemma}\label{lem:app-T-C1}
Assume the hypotheses of Theorem~\ref{thm:logconvexity}, and let $g$ be
as in Section~\ref{sec:rate}.  Then the function $s\mapsto T(e^s)$ is
differentiable on $(-\infty,\log\Emax)$,
\[
 \frac{d}{ds}T(e^s)=\frac2{(p')^{1/p}}e^{s/p'}
 \int_0^1\Bigl(\frac1{p'}+g'(s+\log t)\Bigr)
 D'(e^st)(1-t)^{-1/p}\,dt,
\]
and this derivative is continuous in $s$.  In particular,
$T\in C^1(0,\Emax)$.
\end{lemma}

\begin{proof}
Recall from the proof of Theorem~\ref{thm:logconvexity} that $g\in C^1$,
that $g'$ is strictly increasing, and that
\[
 T(e^s)=\frac2{(p')^{1/p}}
      \int_0^1 e^{s/p'}D'(e^st)(1-t)^{-1/p}\,dt.
\]
Since $g'$ is increasing, it has a limit $\ell\in[-\infty,\infty)$ as
$v\to-\infty$.  By Lemma~\ref{lem:bottom},
\[
 g(v)+\frac v2\longrightarrow\log\sqrt{\frac2{\V''(A)}}
 \qquad(\text{as }v\to-\infty),
\]
hence $g(v)-g(v-1)\to-1/2$.  By the mean value theorem,
$g'(v-1)\leq g(v)-g(v-1)\leq g'(v)$, and letting $v\to-\infty$ gives
$\ell=-1/2$.  Therefore, for every $b<\log\Emax$,
\begin{equation}\label{eq:app-gprime-bound}
 -\frac12<g'(v)\leq g'(b)\qquad(v\leq b).
\end{equation}

Let $s_1<s_2<\log\Emax$.  By Lemma~\ref{lem:bottom} and the continuity
of $D'$ on $(0,\Emax)$, there is a constant $C$, depending on $s_2$, such
that $D'(h)\leq Ch^{-1/2}$ for $0<h\leq e^{s_2}$.  Since
\[
 \frac{\partial}{\partial s}\log D'(e^st)=g'(s+\log t),
\]
for $s\in[s_1,s_2]$ and $0<t<1$ we have $s+\log t\leq s_2$, and
by~\eqref{eq:app-gprime-bound},
\begin{align*}
 \Bigl|\frac{\partial}{\partial s}\Bigl(e^{s/p'}D'(e^st)\Bigr)\Bigr|
 &=e^{s/p'}\Bigl|\frac1{p'}+g'(s+\log t)\Bigr|D'(e^st)\\
 &\leq e^{s_2/p'}\Bigl(\frac1{p'}+\max\Bigl\{\frac12,|g'(s_2)|\Bigr\}\Bigr)
 Ce^{-s_1/2}\,t^{-1/2}.
\end{align*}
The function $t^{-1/2}(1-t)^{-1/p}$ belongs to $L^1(0,1)$ because $p>1$,
and the constant in front of it does not depend on $s\in[s_1,s_2]$.  As
in the proof of Lemma~\ref{lem:app-width}, the mean value theorem and the
Dominated Convergence Theorem allow us to differentiate under the integral
sign at every $s\in(s_1,s_2)$, which gives the stated formula.  The
integrand of that formula is continuous in $s$ for each $t\in(0,1)$ and is
dominated by the same function, so the Dominated Convergence Theorem also
shows that the derivative is continuous on $(s_1,s_2)$.  Since
$s_1<s_2<\log\Emax$ are arbitrary, the statement follows, and
$T\in C^1(0,\Emax)$ because $E\mapsto\log E$ is a $C^1$ diffeomorphism
of $(0,\Emax)$ onto $(-\infty,\log\Emax)$.
\end{proof}

\end{document}